%% file: main.tex
\documentclass[11pt]{amsart}
\usepackage[utf8]{inputenc}
\usepackage[T1]{fontenc}
\usepackage{amsmath,amssymb,amsthm,mathtools}
\usepackage{enumitem}
\usepackage[colorlinks=true,linkcolor=blue,citecolor=blue,urlcolor=blue]{hyperref}
\usepackage{xurl}
\theoremstyle{plain}
\newtheorem{theorem}{Theorem}[section]
\newtheorem{lemma}[theorem]{Lemma}
\newtheorem{proposition}[theorem]{Proposition}

\newtheorem{conjecture}[theorem]{Conjecture}
\newtheorem{uniformcovering}[theorem]{Theorem}
\theoremstyle{definition}
\newtheorem{definition}[theorem]{Definition}
\newtheorem{notation}[theorem]{Notation}

\theoremstyle{remark}
\newtheorem{remark}[theorem]{Remark}

\setlist[enumerate]{label=\textup{(\alph*)},ref=\textup{(\alph*)}}
\newcommand{\itemref}[2]{\ref{#1}\ref{#2}}

\newcommand{\Z}{\mathbb{Z}}
\newcommand{\Q}{\mathbb{Q}}
\newcommand{\Qbar}{\overline{\mathbb{Q}}}
\newcommand{\A}{\mathbb{A}}
\renewcommand{\P}{\mathbb{P}}
\newcommand{\Gal}{\operatorname{Gal}}
\newcommand{\Disc}{\operatorname{Disc}}

\newcommand{\ord}{\operatorname{ord}}

\DeclareMathOperator{\Fuj}{Fuj}

\newcommand{\fld}{\Bbbk}
\newcommand{\cmap}{\pi}

\newcommand{\rt}{\alpha}

\newcommand{\stab}[2]{#1_{#2}}

\newcommand{\C}{\mathbb{C}}

\title{Enumerative Galois theory via uniform Bombieri--Lang}
\author{Or Ben-Porath}
\date{December 29, 2026}

\begin{document}

\begin{abstract}
	We count monic irreducible polynomials of degree $n$ in $\Z[x]$ with coefficients in $[-H,H]$ and Galois group different from $S_n$.
	For every $n\ge6$ we prove the bound $\ll_n H^{\lceil n/2\rceil+1}$, improving on the previous bounds of Anderson et al.\ and of Entin.
	For any primitive Galois group other than $A_n$ and $S_n$, we obtain the bound $\ll_n H^7$.

	For a given group $G\le S_n$, we use the recently proved uniform Bombieri--Lang theorem of Alp\"oge et al.\ to relate the counting exponent to the Fujita invariants of subvarieties of the quotient $\A^n/G$.
	We then bound these invariants in terms of the permutation action of $G$ on the roots.
\end{abstract}

\maketitle

\section*{Use of AI}
This paper was written jointly by the author and AI.
The author used Anthropic's Claude Code (including Opus~5.5 and Fable~5.2) and OpenAI's Codex (including Astra~6.2 and~6.3) to discover the results, develop and simplify the proofs, draft the manuscript and formalize the proofs in Lean.
The formalization also used Axiom's Lean Engine (AXLE).

\input{sections/01-intro}
\input{sections/02-preliminaries}
\input{sections/03-fujita}
\input{sections/04-differential-forms}
\input{sections/05-main-results}

\input{sections/99-references}
\end{document}

%% file: sections/01-intro.tex
\section{Introduction}\label{main:sec-intro}

For $n\ge1$ and $H\ge1$ let
\[
	B_n(H)=\bigl\{x^n+a_1x^{n-1}+\dots+a_n\in\Z[x]:
	\max_{1\le i\le n}|a_i|\le H\bigr\}.
\]
For $f\in\Q[x]$ denote by $K_f$ its splitting field over $\Q$, by $G_f=\Gal(K_f/\Q)$ its Galois group and by $\Omega_f$ its set of roots.
If $f$ is separable of degree $n$, the natural action of $G_f$ on $\Omega_f$ embeds $G_f$ in $S_n$ up to conjugacy.
For a subgroup $M\le S_n$, we write $G_f\le M$ if some labelling of the roots gives this inclusion.

Let $\mathcal F_n(H)$ be the set of irreducible polynomials in $B_n(H)$.
We study
\[
	E_n(H)=\#\{f\in\mathcal F_n(H):G_f\ne S_n\}
\]
as $H\to\infty$ with $n$ fixed.
For $G\le S_n$ define
\[
	\begin{aligned}
		B_{n,G}(H)&=\{f\in\mathcal F_n(H):G_f=G\},\\
		B_{n,\le G}(H)&=\{f\in\mathcal F_n(H):G_f\le G\},
	\end{aligned}
\]
where equality and containment are understood up to conjugacy in $S_n$.
We write $N_G(H)$ and $N_{\le G}(H)$ for their respective cardinalities.

We use Vinogradov's notation $\ll$ as well as big-$O$ and little-$o$ notation.
We write $\asymp$ for both $\ll$ and $\gg$, and $\sim$ for asymptotic equivalence.
Implied constants may depend on all fixed parameters.
We use a subscript to emphasise a particular dependence.

\subsection{Van der Waerden's conjecture}\label{main:ss-history}

Van der Waerden \cite[(9)]{vdW} showed that almost all polynomials in $B_n(H)$ have Galois groups $S_n$, and gave a quantitative estimate for the remainder.
He showed \cite[\S1]{vdW} that the number of reducible polynomials in $B_n(H)$ is of order $H^{n-1}$ for $n\ge3$.
Chela \cite[Theorem~1]{Che} later gave an asymptotic formula.

Based on a heuristic analysis of the cubic case, Van der Waerden conjectured that for $n\ge3$ these exceptions are dominated by reducible polynomials \cite[p.~139]{vdW}.
In our notation, this amounts to
\[
	\#\{f\in B_n(H):G_f\ne S_n\}\ll H^{n-1}.
\]

Van der Waerden's estimate was subsequently refined in a series of works \cite{Kno55,Kno56,Gal,Zyw,Die,AGLLSZ,CDtow}.

In 2025 Bhargava \cite[Theorem~1]{Bha} established the conjectured bound, combining estimates for the number of number fields of bounded discriminant with Fourier analysis and a novel use of the double discriminant.

Van der Waerden also suggested that irreducible exceptions are considerably rarer than reducible polynomials \cite[p.~139]{vdW}.
Anderson, Chow, Dietmann, Hokken, Koymans, Lemke Oliver, Sawin and Shusterman formulated this prediction as the strong form of van der Waerden's conjecture.

\begin{conjecture}[{\cite[Conjecture~1.1]{ACDHKLSS}}]\label{main:conj-strong}
	For every $n\ge3$,
	\[
		E_n(H)=o(H^{n-1}).
	\]
\end{conjecture}

Chow and Dietmann \cite[Theorems~1.4 and~1.6]{CD} established Conjecture~\ref{main:conj-strong} for $n=3,4$.
Wang and Xiao \cite[Theorem~1.7]{WX} proved 
\[
	E_3(H)\asymp H(\log H)^3.
\]
The estimates reported by Entin \cite[Theorems~2--5]{Ent} give
\[
	E_4(H)\asymp H^2(\log H)^2.
\]
For $n\ge10$, Bhargava's results \cite[(5) and Corollary~3(a)]{Bha} reduce the problem to the case $G_f=A_n$.
Anderson et al.~\cite[(1.7)]{ACDHKLSS} extended this reduction to all degrees.

A breakthrough of Anderson et al.~\cite[Theorem~1.2]{ACDHKLSS} established Conjecture~\ref{main:conj-strong} for every $n\ge40$, with the quantitative bound
\[
	E_n(H)\ll_n H^{n-1-1/440}.
\]
A striking feature of their proof is the connection they establish between van der Waerden's conjecture and a twisted version of Chowla's conjecture over function fields, which they prove using a topological $h$-principle \cite[Theorems~1.4 and~1.5]{ACDHKLSS}.
We have learned privately that Anderson et al.\ subsequently established Conjecture~\ref{main:conj-strong} for every $n\ge6$.

Two proofs of Conjecture~\ref{main:conj-strong} were recently reported by Entin \cite[Theorems~1.1 and~1.2]{EntVdW}.
The first builds on the approach of Anderson et al.\ for $n\ge6$ and makes use of Bhargava's double discriminant in the remaining case $n=5$.
The second uses the weak Bombieri--Lang conjecture to obtain uniform bounds for the exceptional sets on surfaces of general type, yielding the stronger estimate
\[
	E_n(H)\ll_n H^{n-3/2}\log H
\]
for every $n\ge5$.

\subsection{Results}\label{main:ss-results}

The recent proof of the uniform Bombieri--Lang conjecture by Alp\"oge et al.~\cite[Lang clause]{AAC} allows us to obtain a much sharper bound.

\begin{theorem}\label{main:half}
	For every $n\ge6$,
	\[
		E_n(H)\ll_n H^{\lceil n/2\rceil+1}.
	\]
\end{theorem}

We have learned privately that Anderson et al.\ independently obtained a similar bound.
Our method also yields $E_5(H)\ll_\varepsilon H^{11/3+\varepsilon}$.
Together with Theorem~\ref{main:half} and the known bounds for $n=3,4$, this gives another proof of Conjecture~\ref{main:conj-strong}.

For primitive Galois groups other than $A_n$ and $S_n$, we obtain a considerably stronger result.
Perhaps surprisingly, the exponent of $H$ can be taken to be independent of the degree.

\begin{theorem}\label{main:absolute}
	Let $n\ge3$, let $M\le S_n$ be primitive with $M\ne A_n,S_n$, and let $G\le M$ be transitive.
	Then
	\[
		N_G(H)\ll_n H^7.
	\]
\end{theorem}

For comparison, Bhargava \cite[Corollary~3]{Bha} and Lemke Oliver \cite[Corollary~1.3]{LO} obtained the bounds
\[
	N_G(H)\ll_n H^{n-cn/(\log n)^2}
	\qquad\text{and}\qquad
	N_G(H)\ll_n H^{n-cn/\log n},
\]
respectively, for some absolute constant $c>0$.

\subsection{The optimal exponent}\label{main:rem-further}

For even $n$ the bound in Theorem~\ref{main:half} is almost optimal.
Indeed, Hilbert's irreducibility theorem shows that $\gg H^{n/2}$ of the polynomials $f(x)=g(x^2)$ with $g\in B_{n/2}(H)$ are irreducible.
Their roots occur in pairs $\{\alpha,-\alpha\}$, so $G_f\le S_2\wr S_{n/2}$.

More generally, for imprimitive groups let $n=mr$ with $m,r\ge 2$, and let $I_{m,r}(H)$ count the polynomials in $\mathcal F_n(H)$ whose Galois group preserves a partition into $r$ blocks of size $m$.
Bary-Soroker, the author and Matei \cite[Theorem~1.6]{BSBPM} obtained the bound
\[
	I_{m,r}(H)\ll H^{m+r-1+\varepsilon} \le H^{n/2+1+\varepsilon}.
\]
In a forthcoming paper we establish the following sharp bounds.

\begin{theorem}\label{main:block-count}
	For $m,r\ge2$ with $(m,r)\ne(2,2)$ and $n=mr$,
	\[
		I_{m,r}(H)\asymp
		\begin{cases}
			H^m(\log H)^{r-1}&m\ge r,\\
			H^r&m<r.
		\end{cases}
	\]
\end{theorem}
In the case $(m,r)=(2,2)$, the estimate $I_{2,2}(H)\asymp H^2 (\log H)^2$ is due to Chow and Dietmann \cite[Theorems~1.7 and~1.8]{CD}.

For large $n$, determining the optimal exponent for $E_n(H)$ reduces to estimating the contribution of the alternating group.
Indeed, Theorem~\ref{main:block-count} gives the order of the imprimitive contribution, and Theorem~\ref{main:absolute} bounds the contribution of the primitive groups other than $A_n$ and $S_n$ uniformly.
For $n\ge4$, Bary-Soroker, the author and Matei \cite[Theorem~1.2]{BSBPM} proved that
\[
	N_{A_n}(H)\gg
	\begin{cases}
		H^{n/4}& n\text{ even},\\
		H^{(n+1)/4}& n\text{ odd}.
	\end{cases}
\]
We conjecture that the exponent in the lower bound is optimal up to an additive constant.

\begin{conjecture}\label{main:conj-alternating}
	There is an absolute constant $c$ such that for every $n\ge4$,
	\[
		N_{A_n}(H)\ll_n H^{n/4+c}.
	\]
\end{conjecture}

Let $n$ be sufficiently large and let $p$ be the least prime divisor of $n$.
If $p\ge 5$, then
\[
	E_n(H)\sim N_{A_n}(H).
\]
Indeed, by Theorem~\ref{main:absolute} the other primitive groups contribute $O(H^7)$, which is negligible since $7<n/4$.
In any nontrivial block system both the block size and the number of blocks are at most $n/5$, so the imprimitive contribution is negligible as well.

On the other hand, if $p=2$ or $p=3$, then $n/4+c<n/p$ for sufficiently large $n$, so Conjecture~\ref{main:conj-alternating} would imply
\begin{equation*}
	E_n(H)\sim I_{n/p,p}(H).
\end{equation*}

\subsection*{Methods}

Let $G<S_n$ be a primitive subgroup.
We develop bounds for $N_{\le G}(H)$ in terms of the permutation action of $G$ on the roots.

\subsubsection*{Counting rational points} We begin with the classical observation that an irreducible polynomial $f$ satisfies $G_f\le G$ if and only if its coefficient vector lifts to a rational point under the map
\begin{equation*}
	V_G:=\A^n/G\xlongrightarrow{\cmap}\A^n/S_n=\A^n
\end{equation*}
sending the roots to the coefficients of their monic polynomial.
It therefore suffices to count rational points $y$ of $V_G$ for which the coefficient vector $a=\cmap(y)$ lies in $[-H,H]^n\cap\Z^n$ and the discriminant is nonzero.

We slice $V_G$ by prescribing the values of $k$ integral linear forms in $a$.
Each form can take $O(H)$ values, so there are $O(H^k)$ slices to consider.
To obtain the exponent $k$, it would suffice to bound the number of rational points on each slice uniformly.

The uniform Bombieri--Lang theorem of Alp\"oge et al.~\cite[Lang clause]{AAC} allows us to cover the rational points of each slice by a bounded number of points and positive-dimensional subvarieties of bounded degree that are not of general type.
If the geometric generic slice is irreducible and of general type, a lemma of Davidson and Wooley \cite[Lemma~2.3]{DW} allows us to collect the positive-dimensional subvarieties from \emph{all} the slices into a single proper closed subset of $V_G$.
Outside this subset each slice contributes only $O(1)$ points.
We count the remaining points by induction on dimension, repeating the slicing argument on subvarieties of $V_G$.

The \emph{Fujita invariant} tells us how many cuts suffice to make the geometric generic slice of general type.
Let $Y$ be a subvariety of dimension $r>0$ arising in the induction.
On a smooth projective model $\widetilde Y$ of $Y$, let $L$ be the pullback of the hyperplane at infinity in the coefficient space.
The Fujita invariant $\Fuj(Y)$ \cite[Def.~3.1]{LTT18} is the threshold beyond which $K_{\widetilde Y}+tL$ is big.
Let $F$ be a general slice of $\widetilde Y$ cut out by $k<r$ hyperplanes in the coefficient space.
By adjunction \cite[Prop.~II.8.20]{Har}, the canonical class of $F$ is the restriction of $K_{\widetilde Y}+kL$ to $F$.
Thus if $k>\Fuj(Y)$, the canonical class of $F$ is big and hence $F$ is of general type.
We take $k(Y)$ to be the least nonnegative integer greater than $\Fuj(Y)$.

Noether normalization \cite[Theorem~13.3]{Eis} gives the dimension bound $O(H^{\dim Y})$.
Taking the better of the two bounds at each stage of the induction gives
\[
	N_{\le G}(H)\ll H^{\max_Y\min\{\dim Y,k(Y)\}},
\]
where $Y$ ranges over the positive-dimensional geometrically irreducible closed subvarieties of $V_G$ defined over $\Q$ and not contained in the discriminant locus.

\subsubsection*{Differential forms} To bound $\Fuj(Y)$, we pass to the cover by labelled roots $\tau:\A^n\to V_G$.
This gives a finite cover $\rho:W\to\widetilde Y$ on which the roots $\rt_1,\ldots,\rt_n$ are rational functions.

By the Hurwitz formula \cite[2.41]{Kol13}, to obtain $\Fuj(Y)\le t$ it suffices to construct a nonzero rational top form $\omega$ on $W$ such that
\[
	\operatorname{div}(\omega)+t\rho^*L\ge R_\rho,
\]
where $R_\rho$ is the ramification divisor.
Its coefficient at a prime divisor of ramification index $e$ is $e-1$.
Away from infinity, $\omega$ must therefore vanish to order at least $e-1$.

We give two constructions of such forms.
In the first, we multiply a nonzero wedge of $r$ root differentials by powers of the differences $\rt_i-\rt_j$.
To see how these differences supply the required vanishing, let $g\in G$ generate the inertia group of a prime divisor of ramification index $e$.
Since $g$ acts trivially on the divisor, two roots in the same cycle of $g$ coincide along it whenever they are regular.
If the cycle has length $\lambda$, their difference vanishes to order at least $e/\lambda$.

We assign a nonnegative rational weight $c_{ij}=c_{ji}$ to each pair of roots and put $c_{ii}=0$.
The weight represents the exponent of $\rt_i-\rt_j$ in the product.
We call the weights \emph{admissible} if
\begin{equation*}
	\sum_{i=1}^n c_{i,g(i)}\ge 2\qquad\text{for every }1\ne g\in G.
\end{equation*}
Summing these inequalities over the $e-1$ nonidentity powers of an inertia generator gives a lower bound of $2(e-1)$.
Each ordered pair of distinct letters in a cycle of length $\lambda$ occurs $e/\lambda$ times, exactly the factor in the vanishing estimate.
Counting each unordered pair once gives the required vanishing of order $e-1$ wherever the roots are regular.

At infinity, a difference $\rt_i-\rt_j$ may have a pole even when the roots belong to the same cycle.
The term $t\rho^*L$ must then make up for both the pole and the required vanishing of order $e-1$.
Each root contributes to the pole order of the product according to the total weight of the pairs containing it.
Since the pole order of $d\rt_i$ is at most twice that of $\rt_i$, we obtain
\begin{equation*}
	\Fuj(Y)\le 2+R(c),\qquad R(c):=\max_i\sum_j c_{ij}.
\end{equation*}

\subsubsection*{Auxiliary variables} The construction above gives the exponent
\[
	k=\lfloor 2+R(c)\rfloor+1.
\]
Up to a factor of $H^\varepsilon$, we can save a power of $H$ and recover the loss from rounding by counting more points with the same number of cuts.

To do so, we replace $Y$ by $Y\times\A^h$ and take linear forms in the coordinates
\[
	(\cmap(y),u_1,\ldots,u_h,u_1^d,\ldots,u_h^d).
\]
Each point $y$ counted on $Y$ has $\asymp H^{h/d}$ lifts with integers $u_j$ satisfying $|u_j|\le H^{1/d}$, yet each linear form still takes only $O(H)$ values.
At infinity the powers $u_j^d$ multiply the pole orders of the $u_j$ by $d$, while the only additional differentials are $du_1,\ldots,du_h$.
This allows us to keep the Fujita invariant of the product below $k$ even as $h/d$ approaches $k-1-R(c)$ from below.
Thus $k$ cuts still suffice.

Outside a proper closed subset of $Y$, a positive proportion of the lifts avoid the exceptional subset of $Y\times\A^h$.
Dividing the bound $O(H^k)$ by the number of these lifts gives the exponent $k-h/d$, which we can make arbitrarily close to $1+R(c)$.
Induction on dimension now gives, for every $\varepsilon>0$,
\begin{equation*}
	N_{\le G}(H)\ll H^{1+R(c)+\varepsilon}.
\end{equation*}

\subsubsection*{Applications} Constant weights already give a linear saving in the exponent of $H$.
For $n\ge5$, a proper primitive subgroup of $S_n$ contains no transposition by Jordan's theorem \cite[Theorem~3.3A]{DM}.
Thus every nonidentity element moves at least three letters, so the constant weight $2/3$ is admissible and gives
\begin{equation*}
	1+R(c)=\frac{2n+1}{3}.
\end{equation*}
In particular, this gives our estimate for $n=5$.

For Theorem~\ref{main:half}, let $n\ge6$.
The imprimitive contribution is bounded by Theorem~\ref{main:block-count}.
Suppose first that $G$ contains an odd permutation.
Jordan's theorem then rules out $3$-cycles in $G$, so the constant weight $1/2$ is admissible and gives the exponent $(n+1)/2+\varepsilon$.
For groups contained in $A_n$, it suffices to bound $N_{\le A_n}(H)$.
The presence of all $3$-cycles in $A_n$ prevents any choice of admissible weights from improving on the constant weight $2/3$.

To improve the bound for $A_n$, we use the fact that even permutations preserve the differential form ${dx_1\wedge\cdots\wedge dx_n}$.
By filling $n-r$ of its arguments with suitably chosen vectors depending on the roots, we obtain a nonzero invariant $r$-form on the cover.
This form descends to $Y$, so we no longer need root differences to account for ramification.
Bounding the poles of this form gives $\Fuj(Y)\le n-r+2$, a bound that improves as $r$ increases.
Combining it with the dimension bound gives the exponent
\begin{equation*}
	\min\{r,n-r+3\}\le\lceil n/2\rceil+1,
\end{equation*}
as required for Theorem~\ref{main:half}.

Finally, for Theorem~\ref{main:absolute} it suffices to construct admissible weights with $R(c)<6$ for each primitive subgroup $M\le S_n$ other than $A_n$ and $S_n$.
If every nonidentity element of $M$ moves at least $n/3$ letters, the constant weight $6/n$ suffices.
Otherwise, a theorem of Liebeck and Saxl \cite[Theorem~2]{LS91} embeds $M$ in a wreath product in its product action on tuples of subsets of a fixed size.
We give extra weight to pairs of tuples that differ by the exchange of a single letter in one coordinate.
This gives admissible weights with $R(c)=6-4/n$.
In both cases $1+R(c)<7$, giving $N_{\le M}(H)\ll H^7$.

\subsection{Organisation}\label{main:ss-organisation}
In Section~\ref{main:sec-geometry} we collect geometric preliminaries.
In Section~\ref{main:ss-ideas} we define the Fujita invariant of a variety and use it to bound $N_{\le G}(H)$.
In Section~\ref{main:sec-differential-forms} we develop methods to bound the Fujita invariant in terms of the permutation action of $G$.
In Section~\ref{main:ss-proofs} we prove Theorems~\ref{main:half} and~\ref{main:absolute}.

\subsection*{Formalization}
Theorems~\ref{main:half}, \ref{main:absolute} and~\ref{main:block-count} have been formalized and verified in Lean~4.36.0.
The formal proofs of Theorems~\ref{main:half} and~\ref{main:block-count} use only Lean's standard axioms.
For Theorem~\ref{main:absolute} we additionally assumed a theorem of Liebeck and Saxl \cite[Theorem~2]{LS91}.

We also formalized a proof of Conjecture~\ref{main:conj-strong} with a power saving in every degree, including the estimate stated above for $n=5$.

\smallskip
\noindent\textit{Stronger bounds.}
For $n\ge8$ we formalized the sharper bound
\[
	E_n(H)\ll H^{\lceil n/2\rceil+\varepsilon}.
\]
For Theorem~\ref{main:absolute} we formalized the sharper bound
\[
	N_G(H)\ll H^{11/2+\varepsilon},
\]
assuming a theorem of Guralnick and Magaard \cite[Theorem~1]{GM}.
We do not yet have a satisfactory written account of these proofs.

\smallskip
\noindent\textit{Divergence of the formal proof.}
The formal proofs establish the same results as the written proofs, although the arguments occasionally differ.
The formalization uses a different definition of the least nonnegative integer greater than the Fujita invariant.
In several places the written proof uses cited results that are yet to be formalized.
The formal proof instead establishes their consequences directly or proves weaker results sufficient for our applications.
These differences are indicated in comments in the Lean files.
For a side-by-side comparison of the paper and its Lean formalization, see \href{https://paperback-writer.app/pub/rx3nr5gp/}{Paperback Writer}.

\smallskip
\noindent\textit{Sources.}
We used Mathlib~\cite{MathlibFour}, Stacks~\cite{LeanStacks}, NYLL~\cite{LeanNYLL}, and Tau Ceti~\cite{LeanTauCeti} without change.
We ported code from OpenAI's math repository~\cite{OpenAIMath} to Lean~4.36.0.
We adapted code from \emph{Uniform Bombieri--Lang}~\cite{AAC}, CCDN~\cite{LeanCCDN}, Subspace Theorems~\cite{LeanSubspace}, and the PNT+ Project~\cite{LeanPNT}.

\subsection*{Acknowledgements}

The author thanks Lior Bary-Soroker, Sam Chow, Rainer Dietmann, David Hokken, Vlad Matei and Mark Shusterman for many insightful conversations.
The author is supported by the European Union (ERC, Function Fields, 101161909).

%% file: sections/02-preliminaries.tex
\section{Geometric preliminaries}\label{main:sec-geometry}

We recall the geometric notions used throughout the paper and fix our notation.

\subsection{Varieties}

Throughout the paper, varieties are assumed to be reduced and defined over a field of characteristic zero.
A variety is \emph{irreducible} if it cannot be written as the union of two proper closed subvarieties.
A variety over $K$ is \emph{geometrically irreducible} if it remains irreducible over the algebraic closure $\overline{K}$ of $K$.

For an irreducible variety $X$ over $K$, we denote by $K(X)$ its function field, the field of fractions of the coordinate ring $K[U]$ of any nonempty affine open subset $U\subseteq X$.
The variety $X$ is \emph{normal} if every such coordinate ring is integrally closed in $K(X)$.

For an irreducible closed subvariety $Z\subseteq\A_K^n$ and $z\in Z(K)$, we denote by $T_zZ$ the tangent space of $Z$ at $z$.
Explicitly,
\[
	T_zZ=\{v\in K^n\mid f(z+tv)\equiv 0\pmod{t^2}\text{ for all }f\in I(Z)\},
\]
where $I(Z)$ is the defining ideal of $Z$.
The point $z$ is \emph{smooth} if $\dim_K T_zZ=\dim Z$.

\subsection{Differential forms}

\begin{definition}[rational differential forms]
	Let $X$ be an irreducible variety over $K$, with function field $F=K(X)$.
	The space $\Omega^1_{F/K}$ of rational one-forms on $X$ is the $F$-vector space generated by symbols $df$, for $f\in F$, subject to the relations
	\[
		d(f+g)=df+dg,\qquad d(fg)=f\,dg+g\,df,\qquad dc=0\quad(c\in K).
	\]
	A rational $r$-form is an element of the $r$-th exterior power $\bigwedge_F^r\Omega^1_{F/K}$.
	Thus it is a sum of terms $h\,df_1\wedge\cdots\wedge df_r$ with $h,f_1,\ldots,f_r\in F$.
	The wedge product is multilinear over $F$ and alternating.
	A rational $r$-form is called a \emph{top form} if $r=\dim X$.
\end{definition}

\begin{definition}[evaluation of differential forms]\label{main:def-evaluation}
	Let $X$ be an irreducible variety over $K$ and let $u\in X(K)$ be a smooth point.
	The \emph{value} at $u$ of a rational $r$-form $\omega$ regular at $u$ is an alternating $r$-linear map
	\[
		\omega_u:(T_uX)^r\longrightarrow K.
	\]
	For $f$ regular at $u$ and $v\in T_uX$, the value $(df)_u(v)$ is the coefficient of $t$ in the expansion of $f(u+tv)$ modulo $t^2$ in affine coordinates.
	For $h,f_1,\ldots,f_r$ regular at $u$ and $v_1,\ldots,v_r\in T_uX$,
	\[
		(h\,df_1\wedge\cdots\wedge df_r)_u(v_1,\ldots,v_r)
		=h(u)\det\bigl((df_i)_u(v_j)\bigr)_{1\le i,j\le r}.
	\]
\end{definition}

The following lemma gives a way to construct a nonzero rational top form.

\begin{lemma}[{\cite[Thm.~16.14(a)]{Eis}}]\label{main:lem-transcendence-differentials}
	Let $X$ be an irreducible variety of dimension $r$ over $K$, with function field $F=K(X)$.
	If $t_1,\ldots,t_r$ form a transcendence basis of $F$ over $K$, then $dt_1,\ldots,dt_r$ form an $F$-basis of $\Omega^1_{F/K}$.
	In particular, $dt_1\wedge\cdots\wedge dt_r$ is a nonzero rational top form on $X$.
\end{lemma}

\subsection{Divisors and the canonical class}

Let $X$ be a normal variety over $K$.
A \emph{prime divisor} on $X$ is an irreducible closed subvariety of codimension one.
A divisor on $X$ is a finite formal sum of prime divisors on $X$ with integer coefficients.
A formal sum with rational coefficients is called a \emph{$\Q$-divisor}.
A divisor or $\Q$-divisor is called \emph{effective} if its coefficients are nonnegative.

For a prime divisor $E$ on $X$, the local ring of $X$ at the generic point of $E$ is a discrete valuation ring.
Let $t$ generate its maximal ideal.
Every nonzero $h\in K(X)$ can be written as $h=t^m u$, where $m\in\mathbb Z$ and $u$ is a unit.
The integer $m$ is called the \emph{order of $h$ along $E$}, and denoted $\ord_E(h)$.
A negative order indicates a pole of order $-m$.
The \emph{principal divisor} of $h$ is
\[
	\operatorname{div}(h)=\sum_E\ord_E(h)E,
\]
where the sum runs over all prime divisors on $X$.

Two divisors are called \emph{linearly equivalent} if their difference is a principal divisor.
Two $\Q$-divisors $D,D'$ are called \emph{$\Q$-linearly equivalent}, denoted \mbox{$D\sim_{\Q}D'$}, if $mD$ and $mD'$ are linearly equivalent divisors for some positive integer $m$.
The linear equivalence class of a divisor $D$ is called its \emph{divisor class}.

We extend the notion of order along a prime divisor from rational functions to rational differential forms of top degree and their tensor powers.

\begin{definition}[pluricanonical forms]
	Let $X$ be a smooth irreducible variety of dimension $r$ over $K$.
	The canonical bundle $\omega_X$ is the line bundle of regular top forms on $X$.

	For $m\ge1$, the \emph{$m$-th pluricanonical bundle} is the line bundle $\omega_X^{\otimes m}$.
	If $\eta$ is a local basis of $\omega_X$, then $\eta^{\otimes m}$ is a local basis of $\omega_X^{\otimes m}$.
	A rational $m$-pluricanonical form is a rational section of this bundle.

	Let $\sigma$ be a nonzero rational $m$-pluricanonical form and $E$ a prime divisor on $X$.
	Write $\sigma=h\,\eta^{\otimes m}$, where $\eta$ is a local basis of $\omega_X$ at the generic point of $E$.
	The \emph{order of $\sigma$ along $E$} is $\operatorname{ord}_E(\sigma)=\operatorname{ord}_E(h)$.
	This order is independent of the choice of $\eta$, since two local bases differ by a unit.
\end{definition}

\begin{definition}[the canonical class]\label{main:def-normal-divisor}
	Let $X$ be a normal variety and denote by $X_{\mathrm{reg}}$ its \emph{smooth locus}, the open subset of smooth points of $X$.
	Let $\sigma$ be a nonzero rational $m$-pluricanonical form on $X_{\mathrm{reg}}$.
	Since $X$ is normal, $X_{\mathrm{reg}}$ contains the generic point of every prime divisor $E$ on $X$, so $\ord_E(\sigma)$ is defined for every $E$.
	The \emph{divisor} of $\sigma$ is
	\[
		\operatorname{div}(\sigma)=\sum_E\ord_E(\sigma)E.
	\]
	The \emph{canonical class} $K_X$ is the linear equivalence class of the divisor of a nonzero rational top form on $X$.
	Any two such forms differ by a nonzero rational factor, so their divisors are linearly equivalent.
\end{definition}

\subsection{Finite covers and ramification}

We recall how to construct a finite cover from a finite extension of function fields.
We then describe how ramification relates the canonical classes of the two varieties through the Hurwitz formula.

\begin{definition}[normalization]\label{main:def-normalization}
	Let $X$ be an irreducible variety and $L$ a finite extension of its function field.
	The \emph{normalization of $X$ in $L$} is the variety over $X$ obtained by replacing each affine open $\operatorname{Spec} A$ by $\operatorname{Spec} B$, where $B$ is the integral closure of $A$ in $L$.
\end{definition}

\begin{definition}[ramification along a prime divisor]
	Let $\rho:W\to X$ be a finite cover of normal varieties over $K$.
	For a prime divisor $F$ of $W$, its image $B=\rho(F)$ is a prime divisor of $X$.
	Let $u$ be a local equation for $B$ at its generic point, that is, a rational function on $X$ that vanishes to order one along $B$.
	The \emph{ramification index} of $F$ over $B$ is
	\[
		e=e_{F/B}=\operatorname{ord}_F(u\circ\rho).
	\]

	Assume further that $K(W)/K(X)$ is Galois, with group $\Gamma$.
	Each $g\in\Gamma$ satisfying $g(F)=F$ restricts to an automorphism of $F$.
	The \emph{inertia group} of $F$ consists of those $g$ whose restriction to $F$ is the identity.
\end{definition}

\begin{lemma}\label{main:lem-inertia-orders}
	With the notation of the preceding definition, the inertia group $I_F$ of $F$ is cyclic of order $e_{F/B}$.
	Moreover, if $H\le I_F$ and $h\in K(W)^\times$ is fixed by $H$, then
	\[
		|H|\mid\operatorname{ord}_F(h).
	\]
\end{lemma}
\begin{proof}
	Since the residue field has characteristic zero, the inertia group $I_F$ is cyclic and has order $e_{F/B}$.

	Let $\rho_H:W\to W/H$ be the quotient map and put $B'=\rho_H(F)$.
	The variety $W/H$ is normal, and $\rho_H$ is a finite cover with Galois group $H$.
	Since every element of $H$ fixes $F$ pointwise, the inertia group of $F$ for this cover is $H$ itself.
	By the first assertion, $e_{F/B'}=|H|$.

	Since $K(W/H)=K(W)^H$, we can write $h=h_0\circ\rho_H$ for some $h_0\in K(W/H)^\times$.
	Let $u$ be a local equation for $B'$ at its generic point.
	Write $h_0=u^m v$, where $m=\operatorname{ord}_{B'}(h_0)$ and $v$ is a unit at the generic point of $B'$.
	Both $v$ and $1/v$ are regular at this point, so $v\circ\rho_H$ is a unit at the generic point of $F$.
	Hence
	\[
		\operatorname{ord}_F(h)
		=\operatorname{ord}_F((u^m v)\circ\rho_H)
		=m\operatorname{ord}_F(u\circ\rho_H)
		=m e_{F/B'}
		=m|H|,
	\]
	as claimed.
\end{proof}

\begin{definition}[ramification divisor]\label{main:def-ram-divisor}
	Let $\rho:W\to X$ be a finite cover of normal varieties.
	For each prime divisor $F$ on $W$, let $e_F$ be its ramification index over $\rho(F)$.
	The \emph{ramification divisor} of $\rho$ is
	\[
		R_\rho=\sum_F(e_F-1)F.
	\]
\end{definition}

\begin{theorem}[Hurwitz formula]\label{main:thm-hurwitz}
	Let $\rho:W\to X$ be a finite cover of a smooth variety $X$ by a normal variety $W$ over $\Qbar$.
	Then
	\[
		K_W\sim\rho^*K_X+R_\rho.
	\]
\end{theorem}
\begin{proof}
	By \cite[2.41]{Kol13},
	\[
		K_W\sim\rho^*K_X+R,
	\]
	where the coefficient of a prime divisor $F$ in $R$ is $e_F-1$ whenever the ramification along $F$ is tame.
	Since the ground field has characteristic zero, all ramification is tame.
	Hence $R=R_\rho$.
\end{proof}

\subsection{Positivity and general type}

Two divisors on a smooth projective variety $X$ are called \emph{numerically equivalent} if they have the same intersection number with every curve on $X$.
Linearly equivalent divisors are numerically equivalent.
We denote by $N^1(X)_{\mathbb R}$ the group of divisors on $X$ modulo numerical equivalence, tensored with $\mathbb R$.

\begin{definition}[positivity]
	Let $X$ be a smooth projective variety.
	A divisor on $X$ is called \emph{ample} if some positive multiple of it is linearly equivalent to a hyperplane section of $X$ in some projective embedding.

	The \emph{pseudo-effective cone} is the closed convex cone in $N^1(X)_{\mathbb R}$ generated by the numerical classes of effective divisors, that is, the closure of the set of all finite nonnegative real linear combinations of these classes.

	A numerical class is called \emph{pseudo-effective} if it lies in this cone and \emph{big} if it lies in the interior of this cone.
	A divisor is called \emph{big} (respectively, \emph{pseudo-effective}) if its numerical class is big (respectively, pseudo-effective).
\end{definition}

\begin{lemma}\label{main:lem-big-criterion}
	On a smooth irreducible projective variety $X$, a divisor $D$ is big if and only if some positive multiple of $D$ is linearly equivalent to the sum of an ample divisor and an effective divisor.
\end{lemma}
\begin{proof}
	This follows from \cite[Thm.~2.2.26 and Cor.~2.2.7]{Laz}.
\end{proof}

\begin{definition}[smooth projective model]\label{main:def-smooth-model}
	Let $X$ be an irreducible, locally closed subvariety of projective space over an algebraically closed field.
	A \emph{smooth projective model} of $X$ is a smooth projective variety $\widetilde X$ equipped with a birational map to $X$.

	Given a morphism $\cmap:X\to\A^s$, we call $\widetilde X$ a \emph{smooth projective model of $X$ for $\cmap$} if $\cmap$ extends to a morphism $\varphi:\widetilde X\to\P^s$.
	For a hyperplane $H_0\subset\P^s$ not containing $\varphi(\widetilde X)$, let $L$ be the linear equivalence class of the divisor $\varphi^*H_0$.
	This class is independent of $H_0$, since any two hyperplanes are linearly equivalent.
\end{definition}

\begin{lemma}\label{main:lem-model-exists}
	Every morphism $\cmap:X\to\A^s$ as in Definition~\ref{main:def-smooth-model} admits a smooth projective model.
	If $\cmap$ is generically finite onto its image, then $L$ is big.
\end{lemma}
\begin{proof}
	For $X\subseteq\P^N$, take a resolution of the closure of the graph of $\cmap$ in $\P^N\times\P^s$ \cite[Thm.~3.27]{Kol07}.
	The first projection gives the birational map to $X$ and the second gives $\varphi$.

	If $\cmap$ is generically finite onto its image, then $\dim\varphi(\widetilde X)=\dim X=r$.
	Pulling back the sections of $\mathcal O(m)$ on $\varphi(\widetilde X)$ gives at least $c m^r$ linearly independent sections of $mL$ for some $c>0$ and all sufficiently large $m$.
	Thus $L$ is big \cite[Lemma~2.2.3]{Laz}.
\end{proof}

\begin{definition}[general type]\label{main:def-GT}
	Let $X$ be an irreducible, locally closed subvariety of projective space over an algebraically closed field of characteristic zero, with $\dim X\ge1$.
	We say that $X$ is \emph{of general type} if some smooth projective model of $X$ has big canonical class.
\end{definition}

\subsection{Rational points and general type}\label{main:ss-rational-points}

The following theorem relates the distribution of rational points on a variety to its subvarieties that are not of general type.
It gives uniform bounds both on the number of such subvarieties needed to cover the rational points and on the degrees of their defining equations.

\begin{uniformcovering}[{Uniform Bombieri--Lang, Alp\"oge et al.~\cite[Lang clause]{AAC}}]\label{main:covering}
	For every integer $d\ge1$ there exists $C_d>0$ with the following property.
	Let $N\le d$ and let $X\subseteq\Qbar^N$ be a variety cut out by polynomials of total degree at most $d$.
	Then there exist irreducible closed subsets $Z_1,\ldots,Z_t$ of $X$, with $t\le C_d$, such that
	\[
		X(\Q)=X\cap\Q^N\subseteq\bigcup_{i=1}^t Z_i.
	\]
	Each $Z_i$ is cut out in $\Qbar^N$ by polynomials of total degree at most $C_d$, and each $Z_i$ is either a point or a positive-dimensional variety that is not of general type.
\end{uniformcovering}

\begin{remark}
	The proof of Theorem~\ref{main:covering} is available in Lean, and we know of no proof in ordinary mathematical language.
	Our Lean formalization uses part of the proof of Alp\"oge et al.~\cite{AAC} to establish the bound needed in Proposition~\ref{main:prop-slice-count} without invoking Theorem~\ref{main:covering}.
\end{remark}

Theorem~\ref{main:covering} leaves us with the problem of controlling the positive-dimensional subvarieties in the cover.
A lemma of Davidson and Wooley shows that, on an irreducible complex projective variety of general type, all such subvarieties of bounded degree lie in a single proper closed subset.

\begin{lemma}[{\cite[Lemma~2.3]{DW}}]\label{main:dw}
	Fix $\delta\ge1$.
	For a complex projective variety $X$, let $Z_\delta(X)$ be the union of all positive-dimensional irreducible closed subvarieties of $X$ of degree at most $\delta$ that are not of general type.
	\begin{enumerate}
		\item\label{main:dw-proper} If $X$ is irreducible and of general type, then $Z_\delta(X)$ is contained in a proper closed subset of $X$.
		\item\label{main:dw-constructible} If $\mathcal Y\subseteq\P^N_{\C}\times T$ is a projective family over a complex variety $T$, then $\bigcup_{t\in T(\C)} Z_\delta(\mathcal Y_t)$ is constructible in $\mathcal Y$, that is, a finite union of locally closed sets.
	\end{enumerate}
\end{lemma}

%% file: sections/03-fujita.tex
\section{The Fujita invariant}\label{main:ss-ideas}

In this section we bound $N_{\le G}(H)$ in terms of a geometric invariant.
We first construct a variety $V_G$ such that $G_f\le G$ if and only if the coefficient vector of $f$ lifts to a rational point of $V_G$.
We then introduce the Fujita invariants of $V_G$ and its subvarieties and use the results of \S\ref{main:ss-rational-points} to bound the number of such points in terms of these invariants.

\subsection{The Galois quotient}

Fix $G\le S_n$.
We follow the classical quotient construction over $\Q$ (see, for example, Serre~\cite[Introduction, p.~xiii]{SerTGT}).
For a tuple $\rt=(\rt_1,\ldots,\rt_n)$, write
\[
	f_\rt(x)=\prod_{i=1}^n(x-\rt_i)=x^n+a_1x^{n-1}+\cdots+a_n.
\]
The map sending $(\rt_1,\ldots,\rt_n)$ to $(a_1,\ldots,a_n)$ induces the finite \emph{coefficient map}
\[
	\cmap\colon V_G=\A^n/G\longrightarrow\A^n/S_n=\A^n.
\]
Over a separable monic polynomial $f\in\Q[x]$ of degree $n$, a geometric point of $V_G$ is a labelling of the roots up to the action of $G$.
This point is rational precisely when the Galois action preserves the corresponding $G$-orbit.
Thus $G_f\le G$ if and only if $f$ has a rational lift to $V_G$.

To count rational points of $V_G$ we embed it in an affine space whose first coordinates are the coefficients.

\begin{lemma}\label{main:lem-affine}
	Let $G\le S_n$.
	Then $V_G$ admits a closed embedding in an affine space over $\Q$ whose first $n$ coordinates are the coefficients $a_1,\ldots,a_n$.
	Projection onto these coordinates is the finite coefficient map $\cmap$.
	For every field extension $\fld/\Q$, the base change $(V_G)_\fld$ is the quotient of $\A^n_\fld$ by $G$.
	In particular, $V_G$ is geometrically irreducible.
\end{lemma}

\begin{proof}
	Put $A=\Q[a_1,\ldots,a_n]$ and $R=\Q[\rt_1,\ldots,\rt_n]$.
	The coordinate ring of $V_G$ is $R^G$, the polynomials fixed by every permutation in $G$.
	Each root is integral over $A$, so $R$ is finite over $A$.
	Its $A$-submodule $R^G$ is finite as well, since $A$ is Noetherian.
	Adjoining module generators of $R^G$ to the coefficients gives the asserted closed embedding.

	Consider the projection from $R$ onto $R^G$ that sends $P$ to its average $|G|^{-1}\sum_{g\in G}g(P)$.
	The same formula after extending scalars to $\fld$ projects onto $\fld[\rt_1,\ldots,\rt_n]^G$.
	Thus the quotient commutes with field extension.
	Since $\Qbar[\rt_1,\ldots,\rt_n]^G$ is a subring of a polynomial ring, it is a domain.
	Hence $V_G$ is geometrically irreducible.
\end{proof}

\begin{notation}\label{main:not-count}
	For $N\ge n$ let $\cmap:\A^N\to\A^n$ be the projection to the first $n$ coordinates, and put $\lvert a\rvert:=\max_i\lvert a_i\rvert$ for $a\in\Q^n$.
	Let $Y,Z\subseteq\A^N_{\Q}$ be closed subsets such that $\cmap|_Y$ has finite fibres.
	For $H\ge1$ put
	\[
		\mathcal{N}(Y,Z;H):=\#\bigl\{y\in Y(\Q)\setminus Z:\ \cmap(y)\in\Z^n,\ \lvert\cmap(y)\rvert\le H\bigr\}.
	\]
	Denote the discriminant hypersurface by
	\[
		\Delta=\{(a_1,\ldots,a_n)\in\A^n:
		\Disc(x^n+a_1x^{n-1}+\cdots+a_n)=0\},
	\]
	and set $D=\cmap^{-1}(\Delta)$.
\end{notation}

Each $f\in B_{n,\le G}(H)$ is irreducible, hence separable, so its coefficient vector lies off $\Delta$.
A labelling for which $G_f\le G$ gives a rational point of $V_G$ above that vector.
Since distinct polynomials have distinct coefficients, we have the following bound.

\begin{lemma}\label{main:lem-points}
	For every $G\le S_n$ and $H\ge1$,
	\[
		N_{\le G}(H)\le\mathcal N(V_G,D;H).
	\]
\end{lemma}

\subsection{Linear slices}

To bound $\mathcal N(V_G,D;H)$, we proceed by induction on dimension.
At each step we count points on a subvariety $Y$ outside a proper closed subset, leaving the remaining points for the induction.
We carry out this step for an arbitrary finite morphism to affine space.

Let $Y$ be a geometrically irreducible affine variety over $\Q$ of dimension $r$ and let $\cmap:Y\to\A^s$ be a finite morphism over $\Q$.
Write 
\[
\cmap(y)=a=(a_1,\ldots,a_s).
\]
By adjoining these coordinates to an affine embedding of $Y$, we may take them to be the first $s$ coordinates.
Thus $\mathcal N(Y,Z;H)$ in Notation~\ref{main:not-count} counts the points $y\in Y(\Q)\setminus Z$ for which $a\in[-H,H]^s\cap\Z^s$.

By Noether normalization \cite[Theorem~13.3]{Eis}, we can choose $r$ integral linear forms in $a$ whose values determine a point of $\cmap(Y)$ up to boundedly many choices.
Since the fibres of $\cmap$ have uniformly bounded cardinality and each form takes $O(H)$ values, this gives the dimension bound
\[
	\mathcal N(Y,Z;H)\ll_{Y,\cmap}H^r.
\]

To save a power of $H$, we use fewer forms.
Fixing the values of $k<r$ forms divides the points among $O(H^k)$ slices.
A slice can still contain many points.
We will choose the forms so that, outside a single proper closed subset $E$ of $Y$, each slice contains only boundedly many rational points.
Summing over the slices then gives $O(H^k)$ points outside $E$.
In the application to $V_G$, the remaining points lie in $E\setminus D$.
We count them by applying the induction hypothesis to the components of the Zariski closure of $E(\Q)\setminus D$, each of smaller dimension than $Y$.

\begin{definition}[linear slice]
	Fix $1\le k<r$ and integral linear forms $\ell_1,\ldots,\ell_k$ in $a$ for which the map
	\[
		\psi\colon Y\longrightarrow\A^k,\qquad
		y\longmapsto(\ell_1(a),\ldots,\ell_k(a))
	\]
	is dominant.
	For $b=(b_1,\ldots,b_k)$, the \emph{linear slice at $b$} is $Y_b=\psi^{-1}(b)$.
\end{definition}

For $a\in[-H,H]^s\cap\Z^s$, each $\ell_i(a)=\sum_j c_{ij}a_j$ is an integer of absolute value at most $H\sum_j|c_{ij}|$.
There are therefore $O(H)$ choices for each $b_i$ and $O(H^k)$ slices to consider.

\begin{definition}[geometric generic fibre]
	For a dominant morphism $Y\to T$ with $T$ integral, the \emph{geometric generic fibre} is the fibre over the generic point of $T$, extended to an algebraic closure of its function field.

	For $\psi:Y\to\A^k$, this amounts to taking $b_1,\ldots,b_k$ to be independent indeterminates and forming the slice over $\overline{\Q(b_1,\ldots,b_k)}$.
\end{definition}

\begin{proposition}\label{main:prop-slice-count}
	Let $\psi:Y\to\A^k$ be a dominant map given by $k$ integral linear forms in the coordinates of $\cmap$.
	Suppose its geometric generic fibre is irreducible and of general type.
	Then there is a proper closed subset $E\subsetneq Y$ defined over $\Q$ such that $Y_b(\Q)\setminus E$ has bounded cardinality, uniformly in $b\in\Z^k$.
	In particular, $\mathcal N(Y,E;H)\ll_{Y,\cmap,\psi} H^k$.
\end{proposition}

\begin{proof}
	Fix an embedding $Y\subseteq\A^N$ in which $\cmap$ is the projection onto the first $s$ coordinates.
	Each slice $Y_b$ is cut out by the equations of $Y$ and the linear equations $\ell_i(a)=b_i$.
	Taking $d$ to be the maximum of $N$ and the degrees of the equations of $Y$, Theorem~\ref{main:covering} covers $Y_b(\Q)$ by at most $C_d$ irreducible closed sets $Z_{b,j}\subseteq (Y_b)_{\Qbar}$, with the same $C_d$ for every $b$.
	To obtain an exceptional set independent of $H$, let $S$ be the union of the positive-dimensional $Z_{b,j}$ over all $b\in\Z^k$.

	Let $\mathcal Y$ be the closure of the graph of $\psi$ in $\P^N\times\A^k$.
	After extending scalars to $\C$, write $\mathcal Y_b$ for the fibre of $\mathcal Y_{\C}$ over $b\in\C^k$.
	We use Lemma~\ref{main:dw} with degree bound $\delta=C_d^N$.
	Set
	\[
		W_b=Z_\delta(\mathcal Y_b),\qquad
		W=\bigcup_{b\in\C^k} W_b.
	\]
	Thus $W_b$ consists of the points lying on a positive-dimensional irreducible subvariety of $\mathcal Y_b$ of degree at most $\delta$ that is not of general type.

	If $\dim Z_{b,j}>0$, the piece $(Z_{b,j})_{\C}$ is dense and open in its projective closure in $\mathcal Y_b$, so the closure is also not of general type.
	Its degree is at most $\delta$ by B\'ezout's theorem.
	Hence $(Z_{b,j})_{\C}\subseteq W_b$.

	For $b$ with algebraically independent coordinates over $\Qbar$, the slice $Y_b$ is a scalar extension of the geometric generic fibre of $\psi$.
	Its projective closure $\mathcal Y_b$ is therefore irreducible and of general type.
	By Lemma~\itemref{main:dw}{main:dw-proper}, $W_b$ is not dense in $\mathcal Y_b$.

	By Lemma~\itemref{main:dw}{main:dw-constructible}, $W$ is constructible.
	It follows that $W$ is not dense in $\mathcal Y_{\C}$.
	Indeed, if it were dense, it would contain a nonempty open subset $U$.
	Since the projection to $\A^k_{\C}$ is dominant, the image of $U$ would then contain a nonempty open subset, and hence a parameter $b$ with algebraically independent coordinates over $\Qbar$.
	Then $U\cap\mathcal Y_b$ is a nonempty open subset of $\mathcal Y_b$ contained in $W_b$, contradicting the preceding paragraph.

	Let $T$ be the Zariski closure of $S$ in $Y_{\Qbar}$.
	Since $W$ contains every $(Z_{b,j})_{\C}$ with $\dim Z_{b,j}>0$, its closure contains $T_{\C}$.
	If $T$ were all of $Y_{\Qbar}$, then $\overline W$ would contain $Y_{\C}$ and hence all of $\mathcal Y_{\C}$, contradicting the previous paragraph.
	Thus $T$ is proper.
	It is defined over a number field, so it has finitely many Galois conjugates.
	Their union $E$ is defined over $\Q$ and is proper because $Y$ is geometrically irreducible.

	Outside $E$, the cover of each $Y_b(\Q)$ contributes at most $C_d$ points.
	Summing over the $O(H^k)$ slices arising from $a\in[-H,H]^s\cap\Z^s$ gives
	\[
		\mathcal N(Y,E;H)\ll H^k,
	\]
	as required.
\end{proof}

\subsection{The counting exponent}

To apply Proposition~\ref{main:prop-slice-count}, we need to choose sufficiently many linear forms so that the geometric generic fibre is irreducible and of general type.
By the adjunction formula, each hyperplane cut adds one hyperplane class to the canonical class before restriction.
The Fujita invariant tells us how many such additions suffice to obtain a big divisor.

\begin{definition}[Fujita invariant {\cite[Def.~3.1]{LTT18}}]\label{main:def-fujita}
	Let $\cmap:Y\to\A^s$ be a finite morphism from a geometrically irreducible affine variety over $\Q$.
	Suppose $\dim Y>0$ and let $\widetilde Y$ be a smooth projective model of $Y_{\Qbar}$ for $\cmap$.
	Let $\varphi:\widetilde Y\to\P^s$ be the extension of $\cmap$ and let $L$ be the pull-back under $\varphi$ of the hyperplane class on $\P^s$.
	The \emph{Fujita invariant} of $Y$ with respect to $\cmap$ is
	\[
		\Fuj(Y)=\min\{t\in\mathbb R:K_{\widetilde Y}+tL\text{ is pseudo-effective}\}.
	\]
	Denote by $k(Y)$ the least nonnegative integer greater than $\Fuj(Y)$.
	Thus
	\[
		k(Y)=\max\{0,\lfloor \Fuj(Y)\rfloor+1\}.
	\]
	For a zero-dimensional $Y$ put $k(Y)=0$.
\end{definition}

\begin{lemma}\label{main:lem-fujita-threshold}
	For $Y$ as in Definition~\ref{main:def-fujita} with $\dim Y>0$, the minimum defining $\Fuj(Y)$ exists and is independent of the choice of model.
	For every $t\in\mathbb R$,
	\[
		K_{\widetilde Y}+tL\text{ is big}\quad\Longleftrightarrow\quad t>\Fuj(Y).
	\]
\end{lemma}
\begin{proof}
	By Lemma~\ref{main:lem-model-exists}, $L$ is big.
	The existence of the minimum and its independence of the model follow from \cite[Def.~3.1]{LTT18} and the discussion immediately following it.
	The equivalence follows from the proof of \cite[Lemma~3.2]{LTT18}.
\end{proof}

\begin{lemma}\label{main:lem-choice-slices}
	Let $r=\dim Y$.
	If $1\le k(Y)<r$, then one can choose $k(Y)$ integral linear forms in the coordinates of $\cmap$ such that the resulting map $\psi:Y\to\A^{k(Y)}$ is dominant and its geometric generic fibre is irreducible and of general type.
\end{lemma}
\begin{proof}
	Fix a smooth projective model $\widetilde Y$ for $\cmap$ and put $k=k(Y)$.
	As $k>\Fuj(Y)$, Lemma~\ref{main:lem-fujita-threshold} implies that $K_{\widetilde Y}+kL$ is big.

	Choose general hyperplanes $H_1,\ldots,H_k$ in $\P^s$ and put
	\[
		F=\varphi^{-1}(H_1\cap\cdots\cap H_k).
	\]
	Since the pull-backs of hyperplanes form a base-point-free linear system, Bertini's theorem \cite[Cor.~III.10.9]{Har} gives a smooth divisor at each step.
	Thus $\dim F=r-k$.
	Since $k<r=\dim\varphi(\widetilde Y)$, $F$ is connected by \cite[Thm.~2.1(A)]{FL}, and hence irreducible.
	Applying the adjunction formula \cite[Prop.~II.8.20]{Har} successively to the $k$ hyperplane cuts gives
	\[
		K_F=(K_{\widetilde Y}+kL)|_F.
	\]

	It remains to show that the restriction to $F$ is big.
	By Lemma~\ref{main:lem-big-criterion}, on $\widetilde Y$ we can write
	\[
		m(K_{\widetilde Y}+kL)\sim A+E
	\]
	for some positive integer $m$, with $A$ ample and $E$ effective.
	Fix such a decomposition.
	A general $F$ is not contained in the support of $E$, so $E|_F$ is effective, while $A|_F$ is ample.
	Restricting the displayed equivalence to $F$ gives
	\[
		mK_F\sim A|_F+E|_F.
	\]
	By Lemma~\ref{main:lem-big-criterion}, $K_F$ is big, so $F$ is of general type.

	It remains to find fixed integral forms for which the conclusion holds for general $b$.
	Write the hyperplane equations in affine coordinates as $\ell_i(a)=b_i$.
	The cuts defining $F$ and $Y_b$ agree on a common dense open subset of $\widetilde Y$ and $Y$.
	For general hyperplanes, the cuts of both complements have dimension at most $r-k-1$.
	Thus the common part is dense in both $F$ and $Y_b$, since every component of $Y_b$ has dimension at least $r-k$.
	By the preceding argument, there is a nonempty open set $U$ of pairs $(\ell,b)$ such that, for each pair in $U$, the slice $Y_b$ has a smooth irreducible projective model $F$ with big canonical class.
	The projection of $U$ to the space of forms is open and nonempty, so it contains an integral tuple $\ell$.
	Fixing one such tuple, we find that the values of $b$ for which $(\ell,b)\in U$ form a nonempty open subset of $\A^k$.
	Thus $\psi$ is dominant and its geometric generic fibre is irreducible and of general type, as required.
\end{proof}

\begin{proposition}\label{main:prop-outside-exceptional}
	Let $Y$ be a geometrically irreducible affine variety over $\Q$ of dimension $r>0$, and let $\cmap:Y\to\A^s$ be a finite morphism over $\Q$.
	There exists a proper closed subset $E\subsetneq Y$ defined over $\Q$ such that for every $H\ge1$,
	\[
		\mathcal N(Y,E;H)\ll H^{\min\{r,k(Y)\}}.
	\]
\end{proposition}
\begin{proof}
	For $1\le k(Y)<r$, apply Proposition~\ref{main:prop-slice-count} to the slices supplied by Lemma~\ref{main:lem-choice-slices}.
	If $k(Y)\ge r$, the dimension bound suffices, with $E=\emptyset$.
	If $k(Y)=0$, then $K_{\widetilde Y}$ is big by Lemma~\ref{main:lem-fujita-threshold}.
	In the cover of $Y$ given by Theorem~\ref{main:covering}, the positive-dimensional sets are therefore proper.
	Taking their union with its Galois conjugates as $E$ leaves only boundedly many points outside $E$.
\end{proof}

We now return to the coefficient map $\cmap:V_G\to\A^n$ and its restrictions to closed subvarieties $Y\subseteq V_G$.
It remains to count the points on the exceptional set outside $D$.
Induction on dimension brings in the Fujita invariants of the subvarieties of $Y$.

\begin{definition}[the exponent $\beta(Y)$]
	Let $Y\subseteq V_G$ be a geometrically irreducible closed subvariety defined over $\Q$ and not contained in $D$.
	Put
	\[
		\beta(Y)=\max_Z\min\{\dim Z,k(Z)\},
	\]
	where $Z$ ranges over the geometrically irreducible closed subvarieties of $Y$ defined over $\Q$ and not contained in $D$.
\end{definition}

\begin{theorem}\label{main:counting}
	Let $G\le S_n$ and let $D\subseteq V_G$ be the inverse image of the discriminant hypersurface under the coefficient map.
	Let $Y\subseteq V_G$ be a geometrically irreducible closed subvariety defined over $\Q$ and not contained in $D$.
	Then for every $H\ge1$,
	\[
		\mathcal{N}(Y,D;H)\ll H^{\beta(Y)}.
	\]
\end{theorem}
\begin{proof}
	A point contributes at most one to the count.
	In positive dimension, Proposition~\ref{main:prop-outside-exceptional} gives the required bound outside a proper closed subset $E$ of $Y$.
	Put $S=E(\Q)\setminus D$ and write its Zariski closure in $Y_{\Qbar}$ as a union of irreducible components $Z_1,\ldots,Z_m$.
	For each $i$, put
	\[
		U_i=Z_i\setminus\bigcup_{j\ne i} Z_j.
	\]
	Since $U_i$ is open in $\overline S$ and dense in $Z_i$, the set $S\cap U_i$ is dense in $Z_i$.
	Its points are rational, so every Galois automorphism fixes its closure $Z_i$.
	Thus $Z_i$ is defined over $\Q$.
	Apply induction to $Z_i$ with excluded set $D\cap Z_i$.
	Each $Z_i$ has smaller dimension than $Y$, and $\beta(Z_i)\le\beta(Y)$.
	Summing over $i$ completes the proof.
\end{proof}

%% file: sections/04-differential-forms.tex
\section{Differential forms}\label{main:sec-differential-forms}

In this section we bound $N_{\le G}(H)$ in terms of the action of $G$ on the roots.
By Lemma~\ref{main:lem-points} and Theorem~\ref{main:counting}, it suffices to bound the Fujita invariant of each positive-dimensional subvariety $Y$ appearing in the definition of $\beta(V_G)$.
We obtain these bounds by constructing differential forms on finite covers of $Y$ on which the roots are labelled.

Throughout this section, let $Y\subseteq V_G$ be a positive-dimensional geometrically irreducible closed subvariety defined over $\Q$ and not contained in $D$.
We work over $\Qbar$ when bounding $\Fuj(Y)$.
Let $\tau:\A^n\to V_G$ be the quotient map and fix an irreducible component $Z$ of $\tau^{-1}(Y)$ over $\Qbar$.

\subsection{The cover of labelled roots}

The inverse image $\tau^{-1}(Y)$ consists of the tuples of labelled roots lying above $Y$.
We use the root coordinates on $Z$ to construct differential forms.
The permutations in $G$ that preserve $Z$ control how these forms descend to $Y$.

The following lemma lets us bound $\Fuj(Y)$ by exhibiting an effective divisor on a finite cover of $\widetilde Y$.

\begin{lemma}
	\label{main:lem-fujita-cover}
	Let $\cmap:Y\to\A^s$ be a finite morphism from a positive-dimensional geometrically irreducible affine variety over $\Q$.
	Let $\rho:W\to\widetilde Y$ be a finite surjective morphism from a normal projective variety to the smooth projective model of $Y$, and let $t\in\Q$.
	If $\rho^*(K_{\widetilde Y}+tL)$ is $\Q$-linearly equivalent to an effective $\Q$-divisor $E$ on $W$, then $\Fuj(Y)\le t$.
\end{lemma}
\begin{proof}
	Pushing forward the equivalence and dividing by $\deg\rho$ gives
	\[
		K_{\widetilde Y}+tL\sim_{\Q}\frac{1}{\deg\rho}\rho_*E.
	\]
	The right-hand side is effective, so by definition, $\Fuj(Y)\le t$, as claimed.
\end{proof}

Let $I(Z)\subseteq\Qbar[X_1,\ldots,X_n]$ be the ideal of polynomials vanishing on $Z$, and let $\rt_i$ denote the image of $X_i$ in
\[
	\Qbar[Z]=\Qbar[X_1,\ldots,X_n]/I(Z).
\]
Taking fraction fields gives
\[
	\Qbar(Z)=\Qbar(\rt_1,\ldots,\rt_n).
\]
The extension $\Qbar(Z)/\Qbar(Y)$ is Galois, since $\Qbar(Z)$ is the splitting field of $\prod_{i=1}^n(x-\rt_i)$ over $\Qbar(Y)$.

Put $r=\dim Z$.
After relabelling the roots, we may assume that $\rt_1,\ldots,\rt_r$ form a transcendence basis of $\Qbar(Z)$ over $\Qbar$.
By Lemma~\ref{main:lem-transcendence-differentials},
\[
	d\rt_1\wedge\cdots\wedge d\rt_r
\]
is a nonzero rational top form on $Z$.

\begin{lemma}\label{main:lem-cycle-pair-order}
	Let $F$ be a prime divisor on the normalization of $\widetilde Y$ in $\Qbar(Z)$, and let $e$ be its ramification index.
	Let $g$ generate the inertia group of $F$.
	Write $\ell_i$ for the pole order of $\rt_i$ along $F$, taking $\ell_i=0$ if $\rt_i$ is regular there.
	If $i\ne j$ belong to the same cycle of $g$ of length $\lambda$, then
	\[
		\operatorname{ord}_F(\rt_i-\rt_j)+\ell_i+\ell_j\ge e/\lambda.
	\]
\end{lemma}
\begin{proof}
	Since $i$ and $j$ belong to the same cycle of $g$, there exists an integer $a$ such that $\rt_j=g^a(\rt_i)$.
	As $g(F)=F$, the two roots have the same order along $F$.
	Put
	\[
		(\beta_i,\beta_j)=
		\begin{cases}
			(\rt_i,\rt_j)&\text{if the roots are regular along }F,\\
			(\rt_i^{-1},\rt_j^{-1})&\text{otherwise}.
		\end{cases}
	\]
	In either case, both functions are regular along $F$ and
	\[
		\operatorname{ord}_F(\beta_i-\beta_j)=\operatorname{ord}_F(\rt_i-\rt_j)+\ell_i+\ell_j.
	\]

	Since $\beta_j=g^a(\beta_i)$ and $g$ acts as the identity on $F$, the restrictions of $\beta_i$ and $\beta_j$ to $F$ coincide.
	Hence
	\[
		\operatorname{ord}_F(\beta_i-\beta_j)>0.
	\]

	The subgroup $H=\langle g^\lambda\rangle$ has order $e/\lambda$ and fixes both $\beta_i$ and $\beta_j$.
	By Lemma~\ref{main:lem-inertia-orders},
	\[
		\frac{e}{\lambda}\mid\operatorname{ord}_F(\beta_i-\beta_j).
	\]
	The assertion follows.
\end{proof}

\subsection{The index bound}

We first bound $\Fuj(Y)$ in terms of the cycle lengths of the elements of $G$ that preserve the chosen component $Z$ of $\tau^{-1}(Y)$.

To construct the effective divisor required by Lemma~\ref{main:lem-fujita-cover}, we multiply a tensor power of a wedge of root differentials by a power of the product of all root differences.
By Lemma~\ref{main:lem-cycle-pair-order}, the cycle lengths of the inertia generators allow us to estimate the order of this product along each ramified divisor.
The following invariants determine how large a power suffices.

\begin{definition}[index and index weight]
	Let $g=C_1\cdots C_t\in S_n$ be a product of disjoint cycles.
	The \emph{index} of $g$ is
	\[
		\operatorname{ind}(g):=\sum_{i=1}^t(|C_i|-1).
	\]
	Write $\ord(g)$ for the order of $g$.
	For $\{1\}\ne G\le S_n$, define the \emph{index weight} of $G$ to be
	\[
		w_G:=\max_{1\ne g\in G}\frac{2(1-1/\ord(g))}{\operatorname{ind}(g)},
	\]
	and put $w_{\{1\}}=0$.
\end{definition}

We now prove our first bound for the Fujita invariant of $Y$ in terms of the index weight of the subgroup of $G$ that preserves $Z$.

\begin{proposition}\label{main:prop-cycle-fujita}
	Let $\stab GZ=\{g\in G:gZ=Z\}$.
	Then
	\[
		\Fuj(Y)\le 2+(n-1)w_{\stab GZ}.
	\]
\end{proposition}

\begin{proof}
	Let $\rho:W\to\widetilde Y$ be the normalization of $\widetilde Y$ in $\Qbar(Z)$.
	The Galois group of $\Qbar(Z)/\Qbar(Y)$ acts on the roots as a subgroup of $\stab GZ$.

	Put $w=w_{\stab GZ}$ and choose a positive integer $m$ such that $mw$ is an integer.
	Let $\eta=d\rt_1\wedge\cdots\wedge d\rt_r$.
	Since $\rt_1,\ldots,\rt_r$ form a transcendence basis, $\eta$ is a nonzero rational top form on $W$.
	As the roots are distinct, the rational $m$-pluricanonical form
	\[
		\sigma=\eta^{\otimes m}\prod_{i<j}(\rt_i-\rt_j)^{mw}
	\]
	is nonzero.
	Then $\sigma/\eta^{\otimes m}$ is a rational function on $W$, so 
    \[
    	\operatorname{div}(\sigma)\sim m\operatorname{div}(\eta)\sim mK_W.
    \]
	By Theorem~\ref{main:thm-hurwitz},
	\[
		\frac1m\operatorname{div}(\sigma)-R_\rho\sim_{\Q}\rho^*K_{\widetilde Y}.
	\]
	Take $L$ to be the pullback of the hyperplane at infinity under $\varphi:\widetilde Y\to\P^n$.
	By Lemma~\ref{main:lem-fujita-cover}, it suffices to prove that the divisor
	\[
		E=\frac1m\operatorname{div}(\sigma)-R_\rho+\bigl(2+(n-1)w\bigr)\rho^*L
	\]
	is effective.

	Fix a prime divisor $F$ on $W$ and put $e=e_F$.
	By Lemma~\ref{main:lem-inertia-orders}, the inertia group of $F$ has a generator $g$ of order $e$.
	Write $\ell_i$ for the pole order of $\rt_i$ along $F$.
	By Lemma~\ref{main:lem-cycle-pair-order}, each of the $\binom{|C|}{2}$ pairs in a cycle $C$ of $g$ satisfies
	\[
		\ord_F(\rt_i-\rt_j)+\ell_i+\ell_j\ge\frac e{|C|}.
	\]
	For pairs in different cycles the left-hand side is nonnegative.
	Summing over the pairs gives
	\[
		\begin{aligned}
			w\sum_{i<j}\bigl(\ord_F(\rt_i-\rt_j)+\ell_i+\ell_j\bigr)
			&\ge w\sum_C\frac e{|C|}\binom{|C|}{2}\\
			&=\frac{ew}{2}\operatorname{ind}(g)\ge e-1.
		\end{aligned}
	\]
	The last inequality follows from the definition of $w$ when $e>1$ and is an equality when $e=1$.

	The form $\eta$ satisfies
	\[
		\ord_F(\eta)\ge -2\sum_i\ell_i.
	\]
	Indeed, if $\rt_i$ is regular along $F$, so is $d\rt_i$.
	Otherwise, $d\rt_i$ has pole order at most $\ell_i+1\le2\ell_i$.
	Thus
	\[
		\begin{aligned}
			\frac1m\ord_F(\sigma)-(e-1)
			&\ge -2\sum_i\ell_i-w\sum_{i<j}(\ell_i+\ell_j)\\
			&=-\bigl(2+(n-1)w\bigr)\sum_i\ell_i.
		\end{aligned}
	\]

	It remains to show that the coefficient of $F$ in $\rho^*L$ is $\sum_i\ell_i$.
	Write
	\[
		\prod_{i=1}^n(x-\rt_i)=x^n+a_1x^{n-1}+\cdots+a_n,
	\]
	and let $s$ be the largest pole order of the coefficients along $F$, taking $s=0$ if all are regular.

	We first show that the coefficient of $F$ in $\rho^*L$ is $s$.
	Recall that $L=\varphi^*H_\infty$, where $H_\infty$ is the hyperplane at infinity in $\P^n$.
	The map $\varphi\circ\rho$ is given in homogeneous coordinates by
	\[
		[1:a_1:\cdots:a_n].
	\]
	Let $z$ be a local parameter at $F$.
	Multiplying by $z^s$ gives
	\[
		[z^s:z^sa_1:\cdots:z^sa_n].
	\]
	By the choice of $s$, all these coordinates are regular at the generic point of $F$, and at least one is a unit.
	Since $H_\infty$ is defined by the vanishing of the first coordinate, its pullback has order $s$ along $F$.

	We next show that $s=\sum_i\ell_i$.
	Each polynomial
	\[
		z^{\ell_i}(x-\rt_i)
	\]
	has regular coefficients and nonzero reduction modulo $z$.
	Indeed, if $\ell_i=0$, its leading coefficient is a unit, and otherwise its constant coefficient is a unit.
	Their product
	\[
		z^{\sum_i\ell_i}(x^n+a_1x^{n-1}+\cdots+a_n)
	\]
	therefore also has regular coefficients and nonzero reduction modulo $z$.
	Thus $\sum_i\ell_i$ is the least exponent needed to clear the poles of all the coefficients, which is precisely $s$.

	Consequently, the coefficient of $F$ in $E$ is at least
	\[
		-\bigl(2+(n-1)w\bigr)\sum_i\ell_i+\bigl(2+(n-1)w\bigr)s=0.
	\]
	Since $F$ was arbitrary, $E$ is effective.
	Lemma~\ref{main:lem-fujita-cover} now gives
	\[
		\Fuj(Y)\le 2+(n-1)w,
	\]
	as claimed.
\end{proof}

Combining Proposition~\ref{main:prop-cycle-fujita} with Theorem~\ref{main:counting} gives a bound for $N_{\le G}(H)$ in terms of the index weight of $G$.

\begin{theorem}\label{main:thm-group}
	Let $n\ge2$ and $G\le S_n$.
	Put
	\[
		e_G:=\lfloor 2+(n-1)w_G\rfloor+1.
	\]
	Then $\beta(V_G)\le e_G$.
	Consequently,
	\[
		N_{\le G}(H)\ll H^{e_G}.
	\]
\end{theorem}

\begin{proof}
	Let $Y$ be a positive-dimensional subvariety appearing in the definition of $\beta(V_G)$.
	Since the stabiliser $\stab GZ$ of $Z$ is a subgroup of $G$, by definition of the index weight $w_{\stab GZ}\le w_G$.
	By Proposition~\ref{main:prop-cycle-fujita},
	\[
		\Fuj(Y)\le 2+(n-1)w_{\stab GZ}\le 2+(n-1)w_G.
	\]
	Thus $k(Y)\le e_G$.
	Since $k(Y)=0$ for points, taking the maximum gives $\beta(V_G)\le e_G$.
	Finally, Lemma~\ref{main:lem-points} and Theorem~\ref{main:counting} give
	\[
		N_{\le G}(H)\le\mathcal N(V_G,D;H)
		\ll H^{\beta(V_G)}
		\le H^{e_G},
	\]
	as claimed.
\end{proof}

\subsection{Weighted pairs of roots}
In the proof of Proposition~\ref{main:prop-cycle-fujita}, we assigned the same weight to every pair of roots.
For a given inertia generator, only pairs in a common cycle were used to bound the vanishing along the ramification divisor.
The estimate for the poles, on the other hand, depended on the total weight of the pairs containing each root.
We can often reduce this total by allowing the weights to vary from pair to pair.

\begin{definition}[admissible weights]\label{main:def-admissible-pairs}
	Let $G\le S_n$.
	A family $c=(c_{ij})$ of nonnegative rational numbers with $c_{ij}=c_{ji}$ and $c_{ii}=0$ is \emph{admissible for $G$} if
	\[
		\sum_{i=1}^n c_{i,g(i)}\ge2
		\qquad\text{for every }1\ne g\in G.
	\]
	For the largest total weight at a root, write
	\[
		R(c):=\max_i\sum_j c_{ij}.
	\]
\end{definition}

\begin{proposition}\label{main:prop-weighted-Y}
	Let $G\le S_n$ and let $c$ be admissible for $G$.
	Then
	\[
		\Fuj(Y)\le 2+R(c).
	\]
	Consequently,
	\[
		N_{\le G}(H)\ll_n H^{\lfloor 2+R(c)\rfloor+1}.
	\]
\end{proposition}

\begin{proof}
	Let $\rho:W\to\widetilde Y$ be as in the proof of Proposition~\ref{main:prop-cycle-fujita}.
	Let
	\[
		\eta=d\rt_1\wedge\cdots\wedge d\rt_r
	\]
	and put
	\[
		\sigma=\eta^{\otimes m}\prod_{i<j}(\rt_i-\rt_j)^{mc_{ij}},
	\]
	where $m$ is a positive integer clearing the denominators of the weights.

	Let $g\in G$ have order $e$ and write $g=C_1\cdots C_t$ as a product of disjoint cycles.
	For $C\in\{C_1,\ldots,C_t\}$, each ordered pair of distinct letters in $C$ occurs exactly $e/|C|$ times among the pairs $(i,g^\nu(i))$ with $1\le\nu<e$.
	By symmetry of the weights,
	\[
		\sum_C\frac{e}{|C|}\sum_{\{i,j\}\subset C}c_{ij}
		=\frac12\sum_{\nu=1}^{e-1}\sum_i c_{i,g^\nu(i)}
		\ge e-1,
	\]
	where the inequality follows by applying the admissibility condition to each nonidentity power of $g$.

	Fix a prime divisor $F$ on $W$ and let $g$ generate its inertia group, of order $e=e_F$.
	Write $\ell_i$ for the pole order of $\rt_i$ along $F$.
	Multiplying the inequality in Lemma~\ref{main:lem-cycle-pair-order} by $c_{ij}$ and summing over pairs gives
	\[
		\sum_{i<j}c_{ij}\bigl(\ord_F(\rt_i-\rt_j)+\ell_i+\ell_j\bigr)
		\ge\sum_C\frac{e}{|C|}\sum_{\{i,j\}\subset C}c_{ij}\ge e-1,
	\]
	since pairs in different cycles contribute nonnegative terms.
	The pole orders satisfy
	\[
		\sum_{i<j}c_{ij}(\ell_i+\ell_j)
		=\sum_i\ell_i\sum_j c_{ij}\le R(c)\sum_i\ell_i.
	\]
	As in the proof of Proposition~\ref{main:prop-cycle-fujita},
	\[
		\ord_F(\eta)\ge -2\sum_i\ell_i.
	\]
	Combining this with the preceding estimates gives
	\[
		\frac1m\ord_F(\sigma)-(e-1)\ge -(2+R(c))\sum_i\ell_i.
	\]
	Since the coefficient of $F$ in $\rho^*L$ is $\sum_i\ell_i$, the argument of Proposition~\ref{main:prop-cycle-fujita} gives
	\[
		\Fuj(Y)\le 2+R(c).
	\]
	The counting bound follows as in the proof of Theorem~\ref{main:thm-group}.
\end{proof}

\subsection{Auxiliary variables}
For any admissible choice of weights $c$, we now reduce the exponent in Proposition~\ref{main:prop-weighted-Y} from $k=\lfloor 2+R(c)\rfloor+1$ to $1+R(c)+\varepsilon$.

The idea is to count more points with the same number of cuts.
Consider one step of the induction on $Y$.
We adjoin $h$ auxiliary variables $u_1,\ldots,u_h$ and, for a positive integer $d$, count points on $Y\times\A^h$ using the coordinates
\[
	(\cmap(y),u_1,\ldots,u_h,u_1^d,\ldots,u_h^d).
\]
Each point $y$ counted on $Y$ gives $\gg H^{h/d}$ points on the product, one for each choice of integers $u_j$ with $|u_j|\le H^{1/d}$.
If the same $O(H^k)$ bound holds on the product, dividing by the number of lifts gives $O(H^{k-h/d})$ points on~$Y$.
In applying this argument we must ensure that enough lifts avoid the exceptional set on the product.

The variables $u_j$ are independent of $y$ on the product, but a linear cut in the new coordinates combines them in the following form
\[
	\ell(\cmap(y))+\sum_{j=1}^h(a_ju_j+b_ju_j^d)=m.
\]
The higher powers of the auxiliary variables can make the resulting slices of general type.

We therefore seek to make $h/d$ as large as possible while keeping the Fujita invariant of the product strictly below $k$.

\begin{proposition}\label{main:prop-pair-fujita}
	Let $G\le S_n$ and let $c$ be admissible for $G$.
	For integers $h\ge0$ and $d\ge1$, put $T=Y\times\A^h$ and define $\Pi\colon T\rightarrow\A^{n+2h}$ by
	\[
    	\Pi(y,u)=(\cmap(y),u_1,\ldots,u_h,u_1^d,\ldots,u_h^d).
	\]
	Let $\Fuj(T)$ denote the Fujita invariant computed with respect to $\Pi$.
	Then
	\[
		\Fuj(T)\le\max\left\{2+R(c),\ 1+R(c)+\frac{h+1}{d}\right\}.
	\]
\end{proposition}

\begin{proof}
	Choose a smooth projective model $\widetilde T$ of $T$ on which $\Pi$ extends to a morphism to $\P^{n+2h}$.
	Let $L$ be the pullback of the hyperplane at infinity under this morphism.
	Let $\rho:W\to\widetilde T$ be the normalization in $\Qbar(Z)(u_1,\ldots,u_h)$.
	Adjoining the independent variables $u_1,\ldots,u_h$ to both $\Qbar(Y)$ and $\Qbar(Z)$ leaves the Galois group unchanged, so it still acts on the roots as a subgroup of $G$.

	As in Proposition~\ref{main:prop-cycle-fujita}, take $\rt_1,\ldots,\rt_r$ to be a transcendence basis of $\Qbar(Z)$ over $\Qbar$.
	Together with $u_1,\ldots,u_h$ they form a transcendence basis of $\Qbar(W)$.
	Thus the rational top form
	\[
		\eta=d\rt_1\wedge\cdots\wedge d\rt_r\wedge du_1\wedge\cdots\wedge du_h
	\]
	is nonzero.
	Choose a positive integer $m$ clearing the denominators of the weights and put
	\[
		P=\prod_{i<j}(\rt_i-\rt_j)^{mc_{ij}},
		\qquad \sigma=\eta^{\otimes m}P.
	\]
	Let $t$ be the upper bound in the statement, that is,
	\[
		t=\max\left\{2+R(c),\ 1+R(c)+\frac{h+1}{d}\right\}.
	\]
	By Theorem~\ref{main:thm-hurwitz},
	\[
		E:=\frac1m\operatorname{div}(\sigma)-R_\rho+t\rho^*L
		\sim_{\Q}\rho^*(K_{\widetilde T}+tL).
	\]
	By Lemma~\ref{main:lem-fujita-cover}, it suffices to show that $E$ is effective.

	Fix a prime divisor $F$ on $W$ and put $e=e_F$.
	Write $\ell_i$ for the pole order of $\rt_i$ along $F$ and put $s=\sum_i\ell_i$.
	The proof of Lemma~\ref{main:lem-cycle-pair-order} applies on $W$ as well, since an inertia generator acts trivially on $F$ and its $\lambda$-th power fixes the roots in each cycle of length $\lambda$.
	Thus the calculation in the proof of Proposition~\ref{main:prop-weighted-Y} gives
	\[
		\frac1m\ord_F(P)=\sum_{i<j}c_{ij}\ord_F(\rt_i-\rt_j)\ge e-1-R(c)s.
	\]

	Let $v$ be the largest pole order of the $u_j$ along $F$, with $v=0$ if $h=0$.
	As in the proof of Proposition~\ref{main:prop-cycle-fujita}, the largest pole order of the polynomial coefficients is $s$.
	Since $\Pi$ also includes the coordinates $u_j$ and $u_j^d$, the coefficient of $F$ in $\rho^*L$ is
	\[
		p=\max\{s,dv\}.
	\]
	If $p=0$, all the differentials in $\eta$ are regular along $F$, so 
    \[
    	\ord_F(\sigma)\ge\ord_F(P)\ge m(e-1).
    \]

	Suppose that $p>0$.
	Write $\eta=df_1\wedge\cdots\wedge df_{r+h}$, where
	\[
		(f_1,\ldots,f_{r+h})=(\rt_1,\ldots,\rt_r,u_1,\ldots,u_h).
	\]
	Let $z$ be a local parameter at $F$ and let $b_i$ be the pole order of $f_i$ along $F$.
	Write $f_i=z^{-b_i}a_i$, where $a_i$ is regular at the generic point of $F$.
	By the product rule,
	\[
		df_i=z^{-b_i}da_i-b_i z^{-b_i-1}a_i\,dz.
	\]
	Put $B=\sum_i b_i$.
	Factoring out the powers of $z$ gives
	\[
		z^B\eta=\bigwedge_{i=1}^{r+h}\left(da_i-b_i a_i\frac{dz}{z}\right).
	\]
	By multilinearity, each term in this expansion is obtained by choosing either $da_i$ or $-b_i a_i\,dz/z$ from each factor.
	Choosing the second summand from two or more factors gives zero, since $dz\wedge dz=0$.
	Every nonzero term therefore contains at most one factor $1/z$, and all the $a_i$ and $da_i$ are regular along $F$.
	Hence $z^{B+1}\eta$ is regular along $F$.
	Since $B\le\sum_{i=1}^r\ell_i+hv\le s+hv$, it follows that
	\[
		\ord_F(\eta)\ge -B-1\ge -s-hv-1.
	\]
	Using $\sigma=\eta^{\otimes m}P$ and the bound for $\ord_F(P)$ gives
	\[
		\begin{aligned}
			\frac1m\ord_F(\sigma)-(e-1)
			&=\ord_F(\eta)+\frac1m\ord_F(P)-(e-1)\\
			&\ge -s-hv-1-R(c)s\\
			&=-(1+R(c))s-hv-1.
		\end{aligned}
	\]

	If $v=0$, then $p=s\ge1$ and
	\[
		(1+R(c))s+hv+1\le (2+R(c))p.
	\]
	If $v>0$, then $1\le v\le p/d$ and
	\[
		(1+R(c))s+hv+1
		\le (1+R(c))p+(h+1)v
		\le\left(1+R(c)+\frac{h+1}{d}\right)p.
	\]
	In either case the right-hand side is at most $tp$.
	Thus the coefficient of $F$ in $E$ is nonnegative for every $F$, and Lemma~\ref{main:lem-fujita-cover} gives $\Fuj(T)\le t$.
\end{proof}

Taking $h=d-1$ in Proposition~\ref{main:prop-pair-fujita}, we retain the bound $2+R(c)$ for the Fujita invariant and save a factor of $H^{1-1/d}$.

We can do better.
Since $k$ cuts suffice whenever the Fujita invariant is strictly less than $k$, we may take any $h$ satisfying
\[
	1+R(c)+\frac{h+1}{d}<k.
\]
Thus we can make $k-h/d$ arbitrarily close to $1+R(c)$, recovering also the loss incurred in rounding up to the next integer.

\begin{theorem}\label{main:thm-pair-bound}
	Let $G\le S_n$ and let $c=(c_{ij})$ be a family of weights admissible for $G$.
	Then, for every $\varepsilon>0$,
	\[
		N_{\le G}(H)\ll H^{1+R(c)+\varepsilon}.
	\]
\end{theorem}

\begin{proof}
	Fix an integer $k>2+R(c)$.
	Since $R(c)$ is rational, there exists an integer $d>2$ such that $dR(c)$ is an integer and $2/d<\varepsilon$.
	Put 
    \[
    	h=d(k-1-R(c))-2.
    \]
	Then $h$ is a positive integer and
	\[
		\max\left\{2+R(c),\,1+R(c)+\frac{h+1}{d}\right\}
		=\max\left\{2+R(c),\,k-\frac1d\right\}<k.
	\]

	Let $Y\subseteq V_G$ be a positive-dimensional geometrically irreducible closed subvariety over $\Q$ not contained in $D$.
	Apply Proposition~\ref{main:prop-pair-fujita} to $T=Y\times\A^h$.
	Therefore $\Fuj(T)<k$, so $k(T)\le k$.

	The map $(y,u)\mapsto(\cmap(y),u)$ is finite since $\cmap$ is finite.
	Adjoining the coordinates $u_j^d$ is a closed embedding, so $\Pi$ is finite as well.
	By Proposition~\ref{main:prop-outside-exceptional}, there is a proper closed subset $E\subsetneq T$ such that the number of rational points of $T\setminus E$ with integral $\Pi$-coordinates of absolute value at most $H$ is $O(H^k)$.

	The next step is to bound the number of lifts $(y,u)$ that lie in $E$ for fixed $y$.
	Since $E$ is a proper closed subset of the affine variety $T$, there exists a nonzero regular function $P$ on $T$ vanishing on $E$.
	Write
	\[
		P(y,u)=\sum_\nu a_\nu(y)u^\nu.
	\]
	Let $E'\subsetneq Y$ be the zero set of one nonzero coefficient $a_\nu$.
	For every $y\in Y(\Q)\setminus E'$, the polynomial $P(y,u)$ in $u$ is nonzero and has degree bounded independently of $y$.

	Of the $\asymp H^{h/d}$ integer tuples $u$ with $|u_j|\le H^{1/d}$, at most $O(H^{(h-1)/d})$ satisfy $P(y,u)=0$ by the Schwartz--Zippel lemma \cite[Cor.~1]{Schwartz}.
	Hence, for $H$ sufficiently large, each $y$ counted by $\mathcal N(Y,E';H)$ admits $\gg H^{h/d}$ lifts $(y,u)$ counted by $\mathcal N(T,E;H)$.
	Dividing by the number of lifts gives
	\[
		\mathcal N(Y,E';H)\ll H^{k-h/d}
		=H^{1+R(c)+2/d}\le H^{1+R(c)+\varepsilon}.
	\]

	The exponent is independent of $Y$.
	As in the proof of Theorem~\ref{main:counting}, the irreducible components of the Zariski closure of $E'(\Q)\setminus D$ are defined over $\Q$ and have smaller dimension than $Y$.
	Since a zero-dimensional variety contributes $O(1)$ points, induction on dimension gives the same bound for $\mathcal N(Y,D;H)$.
	Finally, Lemma~\ref{main:lem-points} gives
	\[
		N_{\le G}(H)\le\mathcal N(V_G,D;H)\ll H^{1+R(c)+\varepsilon},
	\]
    as claimed.
\end{proof}

\subsection{Invariant differential forms}

We now give a different way to bound the Fujita invariant using the permutation action of $G$.
The preceding bounds depend on the cycle structure of the elements of $G$.
Here we exploit the existence of a differential form preserved by $G$.

The resulting bound improves as the dimension of $Y$ increases.
Together with the dimension bound, this is particularly useful for the alternating group, whose action preserves the differential $n$-form $dx_1\wedge\cdots\wedge dx_n$.

\begin{proposition}\label{main:prop-invariant-dimension}
	Let $n\ge4$ and $G\le S_n$.
	Let $d$ be a nonnegative integer and suppose that $G$ preserves the differential $n$-form
	\[
		\Omega=P(x_1,\ldots,x_n)\,dx_1\wedge\cdots\wedge dx_n
	\]
	on $\A^n$, where $P\in\Qbar[x_1,\ldots,x_n]$ has degree at most $d$ in each variable and does not vanish identically on $Z$.
	Then
	\[
		\Fuj(Y)\le n-\dim Y+2+d.
	\]
\end{proposition}
\begin{proof}
	Put $r=\dim Z=\dim Y$ and $s=n-r$.
	Since $Y\not\subseteq D$ and $P$ does not vanish identically on $Z$, we can choose a smooth point $z=(z_1,\ldots,z_n)$ of $Z$ with distinct coordinates and $P(z)\ne0$.
	Fix a basis $v_1,\ldots,v_r$ of $T_zZ$.

	Choose a set $\mathcal B\subseteq\Qbar\setminus\{z_1,\ldots,z_n\}$ of cardinality $n$.
	For $b\in\mathcal B$ and $u=(u_1,\ldots,u_n)$ with $u_i\ne b$ for all $i$, put
	\[
		\xi_b(u)=\left(\frac1{u_1-b},\ldots,\frac1{u_n-b}\right).
	\]
	By the Cauchy determinant formula \cite[(2.7)]{Kra}, the vectors $\xi_b(z)$ for $b\in\mathcal B$ form a basis of $\Qbar^n$.
	We can therefore choose $b_1,\ldots,b_s\in\mathcal B$ so that $\xi_{b_1}(z),\ldots,\xi_{b_s}(z)$ complete $v_1,\ldots,v_r$ to a basis of $\Qbar^n$.

	\emph{Construction of the form.}
	For $u\in\A^n$ and $h_1,\ldots,h_n\in\Qbar^n$, Definition~\ref{main:def-evaluation} gives
	\[
		\Omega_u(h_1,\ldots,h_n)=P(u)\det(h_1,\ldots,h_n),
	\]
	where the vectors $h_1,\ldots,h_n$ are the columns of the matrix.
	Put
    \[
    	Q(x)=\prod_{j=1}^s(x-b_j).
    \]
	For a general point $u=(u_1,\ldots,u_n)\in Z$ and $w_1,\ldots,w_r\in T_uZ$, define
	\[
		\sigma_u(w_1,\ldots,w_r)
		=\left(\prod_{i=1}^n Q(u_i)\right)
		\Omega_u\bigl(\xi_{b_1}(u),\ldots,\xi_{b_s}(u),w_1,\ldots,w_r\bigr).
	\]
	At $z$ the $n$ vectors form a basis, so $\sigma_z(v_1,\ldots,v_r)\ne0$ since $P(z)\ne0$ and $Q(z_i)\ne0$ for all $i$.
	Permuting the coordinates of $u$ permutes those of each $\xi_{b_j}(u)$ in the same way.
	The product is symmetric and $\Omega$ is $G$-invariant.
	Hence every element of $G$ preserving $Z$ fixes $\sigma$.

	Let $\rho:W\to\widetilde Y$ be the normalization of $\widetilde Y$ in $\Qbar(Z)$.
	As in the proof of Proposition~\ref{main:prop-cycle-fujita}, the Galois group of $\Qbar(Z)/\Qbar(Y)$ acts through permutations in $G$ preserving $Z$.
	Thus $\sigma$ is the pullback of a rational top form $\omega$ on $\widetilde Y$.
	Indeed, for any nonzero rational top form $\omega_0$ on $\widetilde Y$, the quotient $\sigma/\rho^*\omega_0$ is a Galois-invariant rational function and hence belongs to $\Qbar(Y)$.

	\emph{The poles of the form.}
	Let $F$ be a prime divisor of $W$ and write $\ell_i$ for the pole order of $\rt_i$ along $F$.
	Multiply row $i$ of the determinant by the factor $Q(\rt_i)$ in the formula for $\sigma$.
	A term in the expansion then uses, for each $i$, either
	\[
		\frac{Q(\rt_i)}{\rt_i-b_j}\qquad\text{or}\qquad Q(\rt_i)\,d\rt_i.
	\]
	The first expression is a polynomial in $\rt_i$ of degree $s-1$.
	The second has pole order at most $(s+2)\ell_i$, since $\deg Q=s$ and $d\rt_i$ has pole order at most $2\ell_i$.
	Thus either choice has pole order at most $(s+2)\ell_i$.
	The factor $P(\rt_1,\ldots,\rt_n)$ has pole order at most $d\sum_i\ell_i$.
	Thus, with $t=s+2+d$,
	\[
		\ord_F(\sigma)\ge -t\sum_i\ell_i.
	\]

	Take $L$ to be the pullback to $\widetilde Y$ of the hyperplane at infinity.
	By the calculation in the proof of Proposition~\ref{main:prop-cycle-fujita}, the coefficient of $F$ in $\rho^*L$ is $\sum_i\ell_i$.
	It follows that $\operatorname{div}(\sigma)+t\rho^*L$ is effective.

	\emph{Descent of the pole bound.}
	Let $B=\rho(F)$ and let $e$ be the ramification index of $F$ over $B$.
	Since $\sigma=\rho^*\omega$, the order along $F$ is
	\[
		\ord_F(\sigma)=e\ord_B(\omega)+e-1.
	\]
	Indeed, if $u$ and $v$ are local parameters at $B$ and $F$, then $\rho^*u=v^e h$ for a unit $h$.
	Choose functions $y_2,\ldots,y_r$ regular at the generic point of $B$ whose restrictions form a transcendence basis of $\Qbar(B)$ over $\Qbar$.
	Then $du\wedge dy_2\wedge\cdots\wedge dy_r$ is a local basis of top forms at $B$.
	Since $\Qbar(F)/\Qbar(B)$ is separable, the pullbacks of $dy_2,\ldots,dy_r$ remain independent on $F$.
	Hence the pullback of this basis has order exactly $e-1$, as
	\[
		d(v^eh)=v^{e-1}(eh\,dv+v\,dh).
	\]

	The coefficient of $\omega$ in the local basis has order $\ord_B(\omega)$, so its pullback has order $e\ord_B(\omega)$.

	If the coefficient of $B$ in $\operatorname{div}(\omega)+tL$ were a negative integer $c$, the coefficient of $F$ in $\operatorname{div}(\sigma)+t\rho^*L$ would be $ec+e-1\le-1$.
	Every prime divisor of $\widetilde Y$ is the image of a prime divisor of $W$.
	Thus $\operatorname{div}(\omega)+tL$ is effective, and
	\[
		\Fuj(Y)\le t=s+2+d=n-r+2+d,
	\]
	as claimed.
\end{proof}

%% file: sections/05-main-results.tex
\section{Proofs of the main results}\label{main:ss-proofs}

\subsection{Proof of Theorem~\ref{main:half}}

Theorem~\ref{main:block-count} gives the required bound for imprimitive groups.
For primitive groups, we distinguish two cases.
We use invariant differential forms for groups contained in $A_n$, and admissible weights for the remaining groups.

\begin{lemma}\label{main:lem-An}
	For $n\ge4$,
	\[
		\beta(V_{A_n})\le\Bigl\lfloor\frac{n+3}{2}\Bigr\rfloor .
	\]
\end{lemma}
\begin{proof}
	Let $Y$ be a positive-dimensional subvariety in the maximum defining $\beta(V_{A_n})$ and put $r=\dim Y$.
	Since every even permutation preserves ${dx_1\wedge\cdots\wedge dx_n}$, Proposition~\ref{main:prop-invariant-dimension} with $P=1$ and $d=0$ gives
	\[
		\Fuj(Y)\le n-r+2,\qquad k(Y)\le n-r+3.
	\]
	It follows that
	\[
		\min\{r,k(Y)\}\le\min\{r,n-r+3\}\le\lfloor(n+3)/2\rfloor.
	\]
	Taking the maximum over $Y$ gives the result.
\end{proof}

\begin{lemma}\label{main:lem-support-count}
	Let $n\ge5$ and let $G\le S_n$ be primitive with $G\ne A_n,S_n$.
	For every $\varepsilon>0$,
	\[
		N_{\le G}(H)\ll H^{(n+1)/2+\varepsilon}.
	\]
\end{lemma}
\begin{proof}
	By Jordan's theorem \cite[Theorem~3.3A]{DM}, $G$ contains neither a transposition nor a $3$-cycle.
	Thus every nonidentity element of $G$ moves at least four letters.

	Consequently, the weights $c_{ij}=1/2$ for $i\ne j$ and $c_{ii}=0$ are admissible for $G$.
	Then
	\[
		R(c)=\max_i\sum_{j\ne i}c_{ij}=(n-1)\cdot\frac{1}{2}=\frac{n-1}{2}.
	\]
	Theorem~\ref{main:thm-pair-bound} gives the result.
\end{proof}

\begin{proof}[Proof of Theorem~\ref{main:half}]
	Let $n\ge6$ and $0<\varepsilon<1/2$.
	Let $f$ be counted by $E_n(H)$.
	Since $f$ is irreducible, $G_f$ is transitive.
	For the imprimitive contribution, sum Theorem~\ref{main:block-count} over the factorizations $n=mr$ with $m,r\ge2$.
	Since $\max\{m,r\}\le n/2$, this gives $O(H^{n/2+\varepsilon})$.
	For the primitive groups contained in $A_n$, Lemma~\ref{main:lem-points}, Theorem~\ref{main:counting} and Lemma~\ref{main:lem-An} give
	\[
		N_{\le A_n}(H)\le\mathcal N(V_{A_n},D;H)\ll H^{\lfloor(n+3)/2\rfloor}=H^{\lceil n/2\rceil+1}.
	\]

	Every remaining group $G=G_f$ is primitive, contains an odd permutation and is a proper subgroup of $S_n$.
	By Lemma~\ref{main:lem-support-count}, summing over the finitely many such groups gives a contribution of $O(H^{(n+1)/2+\varepsilon})$.
	Since
    \[
    	(n+1)/2+\varepsilon<n/2+1\le\lceil n/2\rceil+1,
    \]
    the result follows.
\end{proof}

\subsubsection*{The quintic case} Since $5$ is prime, every transitive subgroup of $S_5$ is primitive.
By Jordan's theorem \cite[Theorem~3.3A]{DM}, every proper primitive subgroup of $S_5$ contains no transposition.
Thus every nonidentity element moves at least three letters, so the constant weight $2/3$ is admissible.
Since $R(c)=8/3$, Theorem~\ref{main:thm-pair-bound} gives
\[
	E_5(H)\ll_\varepsilon H^{11/3+\varepsilon}
\]
upon summing over the finitely many such groups.

\subsection{Proof of Theorem~\ref{main:absolute}}

To prove Theorem~\ref{main:absolute}, it suffices by Theorem~\ref{main:thm-pair-bound} to construct admissible weights $c$ with $R(c)<6$ for every primitive group $M\le S_n$ other than $A_n$ and $S_n$.
If every nonidentity element of $M$ moves at least $n/3$ letters, we can assign the constant weight $6/n$ to every pair of distinct letters.
Otherwise, a theorem of Liebeck and Saxl reduces the problem to the following class of group actions.

\begin{definition}[product action]\label{pair:action}
	Let $s,d\ge1$ and $1\le\ell<s$.
	Write $[s]=\{1,\ldots,s\}$ and let
	\[
		\mathcal U=\binom{[s]}{\ell}^{d}
	\]
	be the set of $d$-tuples of $\ell$-element subsets of $[s]$.
	The \emph{product action} of the wreath product $S_s\wr S_d=S_s^d\rtimes S_d$ on $\mathcal U$ is given by
	\[
		g(U_1,\ldots,U_d)
		=\bigl(g_1(U_{\gamma^{-1}(1)}),\ldots,g_d(U_{\gamma^{-1}(d)})\bigr),
	\]
	where $g=((g_1,\ldots,g_d),\gamma)\in S_s^d\rtimes S_d$.
\end{definition}

We use the following theorem of Liebeck and Saxl, whose proof relies on the classification of finite simple groups.

\begin{theorem}[{\cite[Theorem~2]{LS91}}]\label{pair:minimal-degree}
	Let $M\le S_n$ be primitive.
	If some nonidentity element of $M$ moves fewer than $n/3$ letters, then, after relabelling,
	\[
		A_s^d\le M\le S_s\wr S_d
	\]
	in the product action of Definition~\ref{pair:action} with $s\ge5$ and $1\le\ell\le s/2$.
\end{theorem}

Since $M\le S_s\wr S_d$, the count $N_{\le M}(H)$ is bounded by $N_{\le S_s\wr S_d}(H)$.
To construct admissible weights for the full wreath product, we first relate the number of subsets fixed by a permutation to the number of letters it fixes.

\begin{lemma}\label{pair:fixed-letters}
	Let $g\in S_s$ and $1\le\ell\le s/2$.
	If $g$ fixes more than half of the $\ell$-subsets of $[s]$ as sets, then it fixes at least $\ell$ letters.
\end{lemma}
\begin{proof}
	The assertion is immediate for $g=1$.
	Mark one letter in each nontrivial cycle of $g$, and let $h$ permute the marked letters in a single cycle, fixing all other letters.

	Let $\mathcal F$ be the family of $\ell$-subsets fixed by $g$.
	Since $\mathcal F$ and $h^{-1}(\mathcal F)$ each contain more than half of the $\ell$-subsets, there is a set $U$ such that both $U$ and $h(U)$ belong to $\mathcal F$.
	Every $\ell$-subset fixed by $g$ is a union of cycles of $g$.
	In particular, both $U$ and $h(U)$ are unions of cycles of $g$.
	Since $h$ fixes every unmarked letter, each unmarked letter belongs to $U$ if and only if it belongs to $h(U)$.
	Every cycle of $g$ contains an unmarked letter, so $U=h(U)$.

	Since $h(U)=U$ and the marked letters form a single cycle of $h$, either $U$ or its complement contains no marked letters.
	This set is a union of cycles of $g$, all of which must be trivial, since every nontrivial cycle contains a marked letter.
	Thus $g$ fixes at least $\min\{\ell,s-\ell\}=\ell$ letters, where the equality follows from the assumption $\ell\le s/2$.
\end{proof}

\begin{lemma}\label{pair:product}
	Let $s\ge5$, $1\le\ell\le s/2$, $d\ge1$ and $(\ell,d)\ne(1,1)$.
	There exist admissible weights $c$ for the product action of $S_s\wr S_d$ on $\mathcal U$ with $R(c)<6$.
\end{lemma}
\begin{proof}
	Put $n=|\mathcal U|=\binom{s}{\ell}^d$.
	Define a graph on $\mathcal U$ as follows.
	To obtain a neighbour of $x=(U_1,\ldots,U_d)$, choose a coordinate $i$ and replace one letter of $U_i$ by a letter of $[s]\setminus U_i$.
	Leave all other coordinates unchanged.
	Write $x\sim y$ if $x$ and $y$ are adjacent.
	There are $d$ choices of the coordinate, $\ell$ choices of the letter to remove and $s-\ell$ choices of its replacement.
	Every vertex therefore has degree $db$, where $b=\ell(s-\ell)$.
	Put $c_{xx}=0$ and, for $x\ne y$, put
	\[
		c_{xy}=\frac4n+\frac{2}{db}\,{\bf1}_{x\sim y}.
	\]
	The sum of the weights at each vertex is
	\[
		R(c)=(n-1)\frac4n+db\frac{2}{db}=6-\frac4n.
	\]

	It remains to check admissibility.
	Let $1\ne g=((g_1,\ldots,g_d),\gamma)\in S_s\wr S_d$ fix a fraction $t$ of the tuples, and let $Q$ be the number of tuples $x$ for which $x\sim g(x)$.
	Each of the $n(1-t)$ tuples moved by $g$ contributes $4/n$ to the sum below.
	The $Q$ tuples with $x\sim g(x)$ contribute an additional $2/(db)$ each.
	Hence
	\[
		\sum_{x\in\mathcal U}c_{x,g(x)}
		=n(1-t)\frac4n+Q\frac{2}{db}
		=4(1-t)+\frac{2Q}{db}.
	\]
	Thus admissibility is equivalent to
	\[
		Q\ge (2t-1)db.
	\]
	This holds trivially for $t\le1/2$, so suppose that $t>1/2$.
	Put $N=\binom{s}{\ell}$.
	If $\gamma$ moves $h$, put $j=\gamma^{-1}(h)\ne h$.
	For a tuple fixed by $g$, the choice of $U_j$ forces $U_h=g_h(U_j)$.
	Hence at most $N^{d-1}$ of the $N^d$ tuples are fixed, giving $t\le1/N\le1/5$, a contradiction.
	Thus $\gamma=1$, and since $g\ne1$, some $g_i$ is nontrivial.

	Fix such an $i$.
	Let $A$ be the number of choices of $(U_j)_{j\ne i}$ such that $g_j(U_j)=U_j$ for every $j\ne i$, and let $B$ be the number of $\ell$-subsets of $[s]$ fixed by $g_i$.
	Since $g$ acts coordinatewise,
	\[
		AB=tn=tN^d.
	\]
	Since $A\le N^{d-1}$ and $B\le N$, it follows that
	\[
		B\ge tN>N/2,\qquad A\ge tN^{d-1}.
	\]
	Since $B>N/2$, Lemma~\ref{pair:fixed-letters} implies that $g_i$ fixes $s_0\ge\ell$ letters.

	To bound $Q$ from below, consider tuples $x$ with $g_j(U_j)=U_j$ for all $j\ne i$ and exactly one letter of $U_i$ moved by $g_i$.
	Then $U_i$ and $g_i(U_i)$ share exactly $\ell-1$ letters, so $x\sim g(x)$.
	There are $s-s_0$ choices for the moved letter, $\binom{s_0}{\ell-1}$ choices for the fixed letters of $U_i$, and $A$ choices for the other coordinates.
	Using $A\ge tN^{d-1}$ gives
	\[
		Q\ge A(s-s_0)\binom{s_0}{\ell-1}
		\ge tN^{d-1}(s-s_0)\binom{s_0}{\ell-1}.
	\]

	Suppose first that $\ell\ge2$.
	To bound $\binom{s_0}{\ell-1}$ from below, we start with $\binom{\ell}{\ell-1}=\ell$ and estimate the increase at each successive value of the upper index.
	By Pascal's identity, for every $j\ge\ell$,
	\[
		\binom{j+1}{\ell-1}-\binom{j}{\ell-1}
		=\binom{j}{\ell-2}\ge\binom{\ell-1}{\ell-2}=\ell-1.
	\]
	Since the upper index increases $s_0-\ell$ times, it follows that
	\[
		\binom{s_0}{\ell-1}\ge\ell+(s_0-\ell)(\ell-1).
	\]
	Since $g_i$ moves at least two letters,
	\[
		(s-s_0)(\ell-1)\ge 2(\ell-1)\ge\ell.
	\]
	Combining the two estimates gives
	\[
		(s-s_0)\binom{s_0}{\ell-1}
		\ge (s-s_0)\ell+(s_0-\ell)\ell=\ell(s-\ell)=b.
	\]
    It follows that
    \[
    	Q\ge tN^{d-1}b\ge tdb,
    \]
	where the second inequality uses $N^{d-1}\ge 2^{d-1}\ge d$.

	Now suppose that $\ell=1$.
	Identify each singleton with its unique letter.
	Two tuples are then adjacent if and only if they differ in exactly one coordinate.
	Choose a letter moved by $g_i$ in coordinate $i$ and a letter fixed by $g_j$ in each coordinate $j\ne i$.
	The resulting tuple $x$ differs from $g(x)$ only in coordinate $i$.
	There are at least two choices for the letter in coordinate $i$ and $A$ choices for the remaining coordinates.
	Since $N=s$, this gives
	\[
		Q\ge 2A\ge 2ts^{d-1}.
	\]
	The hypothesis $(\ell,d)\ne(1,1)$ implies $d\ge2$, so $2s^{d-2}\ge 2^{d-1}\ge d$.
	Hence
	\[
		Q\ge 2ts^{d-1}\ge tds\ge td(s-1)=tdb.
	\]
	In both cases $Q\ge tdb\ge (2t-1)db$, as required.
\end{proof}

\begin{proof}[Proof of Theorem~\ref{main:absolute}]
	Let $n\ge3$, let $M\le S_n$ be primitive with $M\ne A_n,S_n$, and let $G\le M$ be transitive.
	If every nonidentity element of $M$ moves at least $n/3$ letters, then the weights $c_{ij}=6/n$ for $i\ne j$ and $c_{ii}=0$ are admissible for $M$, and
	\[
		R(c)=(n-1)\frac6n=6-\frac6n<6.
	\]

	Otherwise, Theorem~\ref{pair:minimal-degree} embeds $M$ in the product action of $S_s\wr S_d$.
	The case $(\ell,d)=(1,1)$ would give $A_n\le M$, contrary to the hypotheses.
	The weights of Lemma~\ref{pair:product} are admissible for $M$ since $M\le S_s\wr S_d$.

	In both cases $R(c)<6$.
	Therefore, applying Theorem~\ref{main:thm-pair-bound} with $\varepsilon$ small enough gives
	\[
		N_G(H)\le N_{\le M}(H)\ll H^{1+R(c)+\varepsilon}\le H^7,
	\]
    as claimed.
\end{proof}